\documentclass[11pt,a4paper]{article}
\usepackage[margin=28mm,footskip=30pt]{geometry}
\usepackage[T1]{fontenc}
\usepackage{graphicx,caption}
\usepackage{booktabs,tabularx}
\usepackage{lmodern,amssymb,mathtools,amsthm,microtype,needspace,enumitem}
\usepackage[titles]{tocloft}
\usepackage[hidelinks]{hyperref}
\numberwithin{equation}{section}
\newtheorem{theorem}{Theorem}[section]
\newtheorem{lemma}[theorem]{Lemma}
\newtheorem{prop}[theorem]{Proposition}
\newtheorem{cor}[theorem]{Corollary}
\theoremstyle{remark}
\newtheorem{remark}[theorem]{Remark}
\newcommand{\R}{\mathbb R}
\newcommand{\Z}{\mathbb Z}
\newcommand{\Fix}{\operatorname{Fix}}
\newcommand{\Crit}{\operatorname{Crit}}
\newcommand{\Ham}{\mathrm{Ham}}
\newcommand{\Sp}{\mathrm{Sp}}
\newcommand{\CZ}{\mu_{\mathrm{CZ}}}
\newcommand{\id}{\mathrm{id}}
\newcommand{\supp}{\operatorname{supp}}
\title{Hamiltonian diffeomorphisms with one or two fixed points}
\author{Hao Jiao and Hang Yuan}\date{}

\makeatletter
\renewcommand{\@maketitle}{%
  \vspace*{22pt}%
  {\centering
    {\LARGE \@title\par}%
    \vspace{13pt}%
    {\normalsize \@author\par}}%
  \vspace{20pt}}
\makeatother

\renewenvironment{abstract}
  {\centering\begin{minipage}{.86\linewidth}%
   \small\noindent\textit{\abstractname.}\enspace\ignorespaces}
  {\end{minipage}\par\vspace{4pt}}

\begin{document}
\maketitle
\begin{abstract}
We exhibit a large class of closed connected symplectic manifolds of real dimension at least six that admit a Hamiltonian diffeomorphism with only one
or two fixed points.
Under a small-period condition on sphere classes of Chern number zero, the minimal number of fixed points among all Hamiltonian diffeomorphisms is one if the minimal Chern number is less than half the real dimension, and two otherwise.
For example, the blow-up of a compact K\"ahler manifold at two points admits
a K\"ahler form for which the minimum is one. On a compact simply connected
Calabi--Yau manifold, the minimum is two whenever the K\"ahler class is not
proportional to a rational class.
\end{abstract}

\begingroup
  \small
  \setlength{\cftbeforesecskip}{6pt}
  \tableofcontents
\endgroup

\section{Introduction}
The \emph{strong Arnold conjecture}, in its formulation allowing degenerate
fixed points~\cite{Arnold,RudyakOprea}, asserts that every Hamiltonian
diffeomorphism \(\phi\) of a closed symplectic manifold \((X,\omega)\) satisfies
\[
  \#\Fix(\phi)\ge \Crit(X),
  \qquad
  \Crit(X):=\min_{f\in C^\infty(X,\R)}\#\{x\in X\mid df_x=0\}.
\]
Both sides count distinct points. The minimum on the right ranges over
all smooth functions, including those with degenerate critical points.
In the nondegenerate formulation, one assumes that all fixed points of
\(\phi\) are nondegenerate and takes the minimum over Morse
functions~\cite{FilippenkoWehrheim}.

Choose a smooth function \(f\) on \(X\) with exactly \(\operatorname{Crit}(X)\) critical points. Each critical point is fixed by the Hamiltonian flow of \(f\). For sufficiently small \(\varepsilon>0\), no nonconstant trajectory returns to its starting point in time \(\varepsilon\). Hence the time-one map of \(\varepsilon f\), which is the time-\(\varepsilon\) map of \(f\), has exactly \(\operatorname{Crit}(X)\) fixed points. The strong Arnold conjecture asserts that no Hamiltonian diffeomorphism of \(X\) can have fewer.

Our main theorem gives a class of symplectic manifolds for which the
minimum falls below this prediction. On a closed symplectic manifold of
dimension \(2d\), the nonvanishing of \([\omega]^d\) and the
Lusternik--Schnirelmann cup-length estimate~\cite{RudyakOprea} give
\(\Crit(X)\ge d+1\). Thus in dimension six the conjecture already
predicts at least four fixed points. We show that in real dimension
\(2d\ge6\), if a sphere class of Chern number zero has sufficiently small
positive symplectic area, the minimum is one or two, according to the
minimal Chern number of \(X\).

Fix a closed, connected symplectic manifold \((X^{2d},\omega_0)\) with
\(d\ge3\). Write \(c_1(Q)\) for the Chern number of a sphere class \(Q\)
with respect to \(\omega_0\). Let \(N_X\) be the positive generator of
\(c_1(\pi_2(X))\), with \(N_X=\infty\) when this group is zero.
Denote by \(\Ham(X,\omega)\) the group of Hamiltonian diffeomorphisms
of \((X,\omega)\).

\Needspace{10\baselineskip}
\begin{theorem}[Uniform small-period criterion]\label{thm:uniform-small-period}
There exist \(\eta>0\) and a convex \(C^\infty\)-neighborhood
\(\mathcal U\) of \(\omega_0\) in the space of symplectic forms on \(X\)
with the following property. Fix \(\omega\in\mathcal U\) admitting a
sphere class \(Q\in\pi_2(X)\) with \(c_1(Q)=0\) and \(0<\omega(Q)<\eta\).
Then
\[
  \min_{\phi\in\Ham(X,\omega)} \#\Fix(\phi)
  =
  \begin{cases}
    1, & N_X<d,\\
    2, & N_X\ge d.
  \end{cases}
\]
When \(N_X<d\), there is also a Hamiltonian diffeomorphism of
\((X,\omega)\) with exactly two fixed points.
\end{theorem}

The neighborhood \(\mathcal U\) and the number \(\eta\) are chosen once for the reference form \(\omega_0\). While we cannot guarantee that \(\omega_0\) admits a Chern-zero sphere class with period in \((0,\eta)\), the theorem applies to every \(\omega\in\mathcal U\) that does. Whether such a class exists, and which class one can use, may depend on \(\omega\).

Each manifold \(X\) in the first column has real dimension at least six.
The middle column describes
symplectic forms \(\omega\) for which a Hamiltonian diffeomorphism has
exactly two fixed points. With \(\omega\) fixed, the last column gives
the least number of fixed points among all maps in \(\Ham(X,\omega)\).

\medskip
{\small\noindent
\begin{tabularx}{\linewidth}{@{}>{\raggedright\arraybackslash}p{.39\linewidth}
                                 @{\hspace{1.45em}}>{\raggedright\arraybackslash}X
                                 @{\hspace{1.15em}}c@{\hspace{.3em}}}
\toprule
\textbf{Manifold and hypotheses} & \textbf{Conclusion} & \textbf{Minimum}\\
\midrule
\(M\times N\), each factor with a sphere class of positive area and Chern number
& Rescaling one factor gives the minimum in~Theorem~\ref{thm:uniform-small-period}.
& \(1,\,2\)\\
\addlinespace[6pt]
\(M\times S^2\), \(\dim_{\mathbb R} M\ge4\), with \(\omega_M(B)c_1(B)>0\) for some \(B\in\pi_2(M)\)
& Any sphere area \(A\ne A_*\) sufficiently close to \(A_*=2\omega_M(B)/c_1(B)\).
& \(1\)\\
\addlinespace[6pt]
Two-point blow-up of a compact K\"ahler~manifold
& A K\"ahler blow-up form with slightly~unequal exceptional line areas.
& \(1\)\\
\addlinespace[6pt]
Smooth Fano manifold with Picard number \(\rho(X)\ge2\)
& A K\"ahler form arbitrarily close to any K\"ahler representative of \(c_1(X)\).
& \(1\)\\
\addlinespace[6pt]
Simply connected Calabi--Yau manifold
& Every K\"ahler class off the rational lines. Such classes exist if \(h^{1,1}(X)\ge2\).
& \(2\)\\
\bottomrule
\end{tabularx}\par}
\smallskip

\vspace{1em}

The five rows correspond to Corollaries~\ref{cor:products}--\ref{cor:calabi-yau} in order.

\paragraph*{AI disclosure.}
We set the research direction, formulated the statements, and outlined the
strategies, using AI tools to develop the detailed arguments.
We acknowledge substantial assistance from AI tools in this work.

\section{Preparing and merging a forest}\label{prepare}

Let \((X^{2d},\omega)\) be a closed, connected symplectic manifold with
\(d\ge3\). We first adjust the actions of the fixed points of a slow Morse
Hamiltonian. Propositions~\ref{discs} and~\ref{forest-merger} then give
conditions under which the vertices of a given forest can be merged to
one fixed point per tree.

Write \(X_{H_t}\) for the vector field
given by \(\iota_{X_{H_t}}\omega=dH_t\) and \(\phi_H^t\) for its flow.
A point \(v\in X\) is a \emph{fixed point} of the time-one map if \(\phi_H^1(v)=v\).
The fixed point is \emph{nondegenerate} precisely when its return derivative
\(D\phi_H^1(v)\colon T_vX\to T_vX\) has no eigenvalue \(1\).
A fixed point \(v\) is \emph{stationary} if \(\phi_H^t(v)=v\) for every \(t\in[0,1]\).
For a stationary point \(v\), its constant-cap action is \(a_v(H)=\int_0^1 H_t(v)\,dt\).
If \(v\) is also nondegenerate, write \(\mu_v\) for its Conley--Zehnder index
with the constant cap \cite{Gutt}.

\subsection{Adjusting the actions at the critical points}\label{subsec:adjusting-actions}

To make the action adjustment uniform, fix a reference form \(\omega_0\)
and let \(\omega\) vary in a convex neighborhood \(\mathcal U\) of
\(\omega_0\) consisting of symplectic forms.
Fix a Morse function \(f:X\to\R\) and let \(\Phi_0\) be the time-one map of
\(H^0=\lambda f\).
We claim that
\[
 \Fix(\Phi_0)=\Crit(f)=:\mathcal V
\]
for all sufficiently small \(\lambda>0\), uniformly in \(\omega\in\mathcal U\).
We record the displacement estimate in a form that also applies to the
perturbed trajectories in Step~3 of Proposition~\ref{forest-merger}.

\Needspace{4\baselineskip}
\begin{lemma}[Short-time displacement]\label{short-time-displacement}
Fix a Euclidean embedding of \(X\), and let \(L\) be a Lipschitz bound
for a smooth vector field \(Z\) in this embedding. Suppose that a
\(C^1\) curve \(x\colon[0,T]\to X\) satisfies
\[
 |\dot x(t)-Z(x(t))|\le\varepsilon |Z(x(t))|
 \qquad (0\le t\le T)
\]
for some \(0\le\varepsilon<1\). Put \(q=1+\varepsilon\). If
\(qe^{qLT}<2\), then
\[
 |x(T)-x(0)|\ge T(2-qe^{qLT})|Z(x(0))|.
\]
In particular, if \(T>0\) and \(x(T)=x(0)\), then \(x\) is constant.
\end{lemma}

\begin{proof}
Write \(u=Z(x(0))\). Along the curve we have
\[
 |Z(x(t))-u|
 \le L|x(t)-x(0)|
 \le L\int_0^t|\dot x(s)|\,ds
 \le qL\int_0^t|Z(x(s))|\,ds.
\]
Gr\"onwall's inequality\footnote{For continuous \(h\ge0\) and constants \(A,B\ge0\), \(h(t)\le A+B\int_0^t h(s)\,ds\) implies \(h(t)\le Ae^{Bt}\).} gives \(|Z(x(t))|\le e^{qLt}|u|\).
Substituting this bound into the integral gives
$ |Z(x(t))-u|\le(e^{qLt}-1)|u|$.
Consequently,
\[
 |\dot x(t)-u|
 \le\varepsilon |Z(x(t))|+|Z(x(t))-u|
 \le(qe^{qLt}-1)|u|.
\]
For \(0\le t\le T\), Cauchy--Schwarz therefore gives
\[
 \langle\dot x(t),u\rangle
 \ge |u|^2-|\dot x(t)-u|\,|u|
 \ge (2-qe^{qLT})|u|^2.
\]
Integrating gives \(\langle x(T)-x(0),u\rangle\ge T(2-qe^{qLT})|u|^2\),
which implies the displacement bound. If \(T>0\) and \(x(T)=x(0)\), the
bound forces \(u=0\). The estimate \(|Z(x(t))|\le e^{qLt}|u|\) then
gives \(Z(x(t))=0\), and hence \(\dot x(t)=0\), throughout.
\end{proof}

We apply the lemma to \(Z=X_f\). Since \(X_{H^0}=\lambda X_f\), the
map \(\Phi_0\) is the time-\(\lambda\) flow of \(X_f\). After shrinking
\(\mathcal U\), continuous dependence of \(X_f\) on \(\omega\) in
\(C^1\) gives a uniform Lipschitz bound \(L\) in the fixed embedding.
Along a trajectory of \(X_f\) we may take \(\varepsilon=0\), so \(q=1\).
If \(e^{L\lambda}<2\), then every \(p\in X\) satisfies
\begin{equation}\label{initial-displacement}
 |\Phi_0(p)-p|\ge\lambda(2-e^{L\lambda})|X_f(p)|.
\end{equation}
Thus every fixed point of \(\Phi_0\) is a critical point of \(f\).
Conversely, the flow of \(X_f\) fixes every zero of \(X_f\), giving the reverse inclusion.

Every point \(v\in\mathcal V\) is stationary and nondegenerate.
Indeed, \(X_f(v)=0\) makes \(v\) stationary.
To see nondegeneracy, take
\(\xi\in T_vX\) and choose a curve \(\gamma\) with \(\gamma(0)=v\)
and \(\dot\gamma(0)=\xi\). Since \(\Phi_0(v)=v\) and \(X_f(v)=0\),
the displacement estimate \eqref{initial-displacement} gives
\[
 \begin{aligned}
 |(D\Phi_0(v)-I)\xi|
 &= \lim_{s\to0}
    \left|\frac{\Phi_0(\gamma(s))-\Phi_0(v)}{s}
    -\frac{\gamma(s)-v}{s}\right|
    = \lim_{s\to0}\frac{|\Phi_0(\gamma(s))-\gamma(s)|}{|s|}\\
 &\ge \lambda(2-e^{L\lambda})
    \lim_{s\to0}\frac{|X_f(\gamma(s))-X_f(v)|}{|s|}
    = \lambda(2-e^{L\lambda})\,|DX_f(v)\xi|.
 \end{aligned}
\]
Since \(f\) is Morse, \(DX_f(v)\) is invertible. Thus \(D\Phi_0(v)\xi\ne\xi\)
for \(\xi\ne0\), proving nondegeneracy.
For \(H^0=\lambda f\) with \(\lambda>0\) sufficiently small, the constant-cap
Conley--Zehnder index of each critical point \(v\) is
\(\mu_v=\operatorname{ind}_f(v)-d\), where \(\operatorname{ind}_f(v)\) is
its Morse index~\cite[Prop.~35(6)]{Gutt}.

\begin{prop}\label{actions}
Fix \(H^0=\lambda f\) with \(\lambda>0\) sufficiently small, and write
\(\Phi_0=\phi_{H^0}^1\).
After shrinking \(\mathcal U\), there is an \(\eta>0\) with the following
property for every \(\omega\in\mathcal U\) and every \(0<\delta<\eta\).
Given a partition \(\mathcal V=P_1\sqcup\cdots\sqcup P_r\) and real numbers
\(c_1,\ldots,c_r\), one can append a Hamiltonian isotopy to the flow of
\(H^0\) so that the resulting Hamiltonian \(H\) satisfies
\[
 a_v(H)\in c_i+\delta\Z \qquad\text{for every }v\in P_i.
\]
The time-one map \(\phi_H^1\) has fixed set \(\mathcal V\) and agrees
with \(\Phi_0\) near \(\mathcal V\).
Each critical point \(v\) of \(f\) remains stationary and retains its constant-cap grading \(\mu_v\).
\end{prop}
\begin{proof}
Choose smooth bump functions \(\rho_v\) on $X$ with pairwise disjoint supports,
each equal to \(1\) near \(v\), and put \(S=\bigcup_v\supp d\rho_v\).
Fix a Riemannian metric on \(X\). For the reference form \(\omega_0\),
the minimum \(m_0=\min_{y\in S}\operatorname{dist}(y,\Phi_0(y))\)
is positive since the compact set \(S\) misses \(\mathcal V\).

For real coefficients \(\kappa_v\), set
\(F=\sum_v\kappa_v\rho_v\) and \(\Psi_t=\phi_F^t\circ\Phi_0\). When all
\(\kappa_v=0\), we have \(\Psi_t=\Phi_0\). By continuous dependence on
\(\omega\) and the coefficients \(\kappa_v\), and compactness of \([0,1]\times S\),
we may shrink \(\mathcal U\) and choose \(\eta>0\) so that for every
\(\omega\in\mathcal U\) and \(\max_v|\kappa_v|<\eta/2\),
\[
 \operatorname{dist}(y,\Psi_t(y))\ge m_0/2 \qquad (y\in S,\ 0\le t\le1).
\]

Now fix \(\omega\in\mathcal U\) and \(0<\delta<\eta\). For each \(v\in P_i\),
choose \(\kappa_v\) so that \(H^0(v)+\kappa_v\) is a point of
\(c_i+\delta\Z\) nearest to \(H^0(v)\). Then \(|\kappa_v|\le\delta/2<\eta/2\),
so the above displacement bound applies.
Every fixed point \(x\) of \(\Psi_t\) lies outside \(S\), where \(\phi_F^{-t}\)
is the identity. Hence \(\Phi_0(x)=\phi_F^{-t}(x)=x\), so \(x\in\mathcal V\).
Conversely, both flows fix each vertex. Thus \(\Fix(\Psi_t)=\mathcal V\).

Take \(H\) to be the smooth concatenation
of \(H^0\) followed by \(F=\sum_v\kappa_v\rho_v\). Near each \(v\in\mathcal V\), \(F\) is constant
with value \(\kappa_v\), so \(\phi_F^t\) is the identity and \(\phi_H^1\) agrees with \(\Phi_0\) near \(v\).
Since \(v\) is stationary during both stages, its constant-cap action
is the sum of the two time integrals,
\[
 a_v(H)=a_v(H^0)+a_v(F)=H^0(v)+\kappa_v.
\]
For \(v\in P_i\), this value lies in \(c_i+\delta\Z\) by the choice of \(\kappa_v\).
The appended linearized path is constant at each \(v\in\mathcal V\), so the
constant-cap grading is preserved.
\end{proof}

\Needspace{9\baselineskip}
\subsection{Local models at the vertices}

Let \(p\) be a point of a symplectic manifold. Two maps defined near \(p\)
have the same \emph{germ at \(p\)} if they agree on some neighborhood of \(p\).
A \emph{symplectic germ} at \(p\) is represented by a local diffeomorphism
that preserves the symplectic form. In the following lemma we use Darboux
coordinates centered at the fixed point \(p\), so \(p\) corresponds to the
origin \(0\in\R^{2d}\).

\begin{lemma}[Local replacement at a fixed point]\label{germ}
Let \(P^{(0)}\) and \(P^{(1)}\) be symplectic germs fixing the origin in
\((\R^{2d},\omega_0)\). Suppose that \(\det(I-DP^{(0)}(0))\) and
\(\det(I-DP^{(1)}(0))\) have the same nonzero sign.
For every sufficiently small ball \(B\) centered at \(0\), there is a
Hamiltonian \(H_t\) supported in \(B\), with \(H_t(0)=0\), whose flow
\(\Psi_t\) satisfies \(\Psi_1\circ P^{(0)}=P^{(1)}\) on a neighborhood
of \(0\). Writing \(D=(P^{(0)})^{-1}(B)\), we have
\[
 \Fix(\Psi_t\circ P^{(0)})\cap D=\Fix(P^{(0)})\cap D=\{0\}
 \qquad\text{for every }t\in[0,1],
\]
and the origin remains nondegenerate throughout the isotopy.
\end{lemma}
\begin{proof}
\emph{Step 1. Join the two germs.}
Let \(P\) be either germ and put \(A=DP(0)\). For \(0<h\le1\), set
\(P_h(x)=h^{-1}P(hx)\). Since \(P(0)=0\), we have
$ P_h(x)=\int_0^1 DP(\tau hx)\,x\,d\tau$ and it extends smoothly to \(h=0\) where it equals \(Ax\).
Moreover, \(DP_h(x)=DP(hx)\), so each \(P_h\) is symplectic and
\(DP_h(0)=A\) throughout. Write \(A_i=DP^{(i)}(0)\) for \(i=0,1\).
Rescaling gives the first and last pieces of the path
\[
 P^{(0)}\ \longrightarrow\ A_0\ \longrightarrow\ A_1\
 \longrightarrow\ P^{(1)}.
\]
For the middle piece, the sign hypothesis gives a smooth symplectic path
\(A_r\), \(0\le r\le1\), from \(A_0\) to \(A_1\), constant near its ends and avoiding
eigenvalue \(1\) \cite[Thm.~29]{Gutt}.
Reparametrize the rescalings to be constant near their ends and concatenate
the three pieces to obtain a smooth path \(Q_s\), \(0\le s\le1\), from
\(Q_0=P^{(0)}\) to \(Q_1=P^{(1)}\). Every \(Q_s\) fixes the origin.

\smallskip\noindent\emph{Step 2. Bound the distance from a point to its image.}
On the first and last pieces, \(DQ_s(0)\) equals \(A_0\) and \(A_1\),
respectively. On the middle piece it follows the path \(A_r\). Thus
\(DQ_s(0)-I\) is invertible throughout, and compactness gives
\[
 m:=\min_{0\le s\le1,\ |u|=1}|(DQ_s(0)-I)u|>0.
\]
Choose \(\rho>0\) small enough that on the ball \(B_\rho=B_\rho(0)\) we have
\(|Q_s(x)-DQ_s(0)x|\le(m/2)|x|\) for every \(s\in[0,1]\).
The triangle inequality gives
$ |Q_s(x)-x|\ge (m/2)|x|$.
Also \(|Q_s(x)|\le M|x|\) for a uniform bound \(M\) on \(\|DQ_s\|\).
Thus, with \(c=m/(2M)\), we obtain
\[
 |y-x|\ge c|y| \qquad\text{for }x\in B_\rho,\quad y=Q_s(x).
\]
We use the image \(y\) in this bound because the Hamiltonian flow will
act by postcomposition. If it moves \(y\ne0\) by less than \(c|y|\),
it cannot carry \(y\) back to \(x\).

\smallskip\noindent\emph{Step 3. Cut off the local Hamiltonian.}
The velocity of the path \(Q_s\) at the image point \(y=Q_s(x)\) is
\(V_s(y)=\dot Q_s(Q_s^{-1}(y))\), so
\( \dot Q_s(x)=V_s(Q_s(x))\). By the inverse function theorem with parameter
and compactness of \([0,1]\), we may shrink \(\rho\) so that all the inverses
\(Q_s^{-1}\) are defined on a neighborhood of \(\overline{B_\rho}\).
Differentiating \(Q_s^*\omega_0=\omega_0\)
gives \(Q_s^*d(\iota_{V_s}\omega_0)=0\), so
\(\iota_{V_s}\omega_0\) is closed. Its primitive \(K_s\) on \(B_\rho\),
normalized by \(K_s(0)=0\), satisfies \(X_{K_s}=V_s\).

Since \(Q_s(0)=0\) for all \(s\), we have \(V_s(0)=0\). Smoothness gives
\(|V_s(y)|\le C|y|\) uniformly in \(s\) on \(B_\rho\). Hence
\(|dK_s(y)|\le C|y|\), and integration along the segment from \(0\) to
\(y\) gives \(|K_s(y)|\le C|y|^2\).
For \(0<R<\rho\), take a smooth cutoff
\(\chi_R\) supported in \(B_R=B_R(0)\), equal to one on \(B_{R/2}\),
with \(0\le\chi_R\le1\) and \(|d\chi_R|\le C/R\).
In the identity
\[
 d(\chi_R K_s)=\chi_R\,dK_s+K_s\,d\chi_R,
\]
the first term has size at most \(C|y|\). Where the second term is
nonzero, \(|y|\le R\), so its size is bounded by
\(C|y|^2/R\le C|y|\). Extending the cutoff Hamiltonian by zero, we
therefore have \(|X_{\chi_R K_s}(y)|\le L|y|\) with \(L\) independent
of both \(s\) and \(R\).

\smallskip\noindent\emph{Step 4. Extend the construction over a short interval.}
For a sufficiently small ball \(B\) centered at \(0\), the local inverse of \(P^{(0)}\) identifies \(B\) with a neighborhood \(D=(P^{(0)})^{-1}(B)\) of \(0\). By nondegeneracy, \(0\) is the only fixed point in \(D\).
Let \(S\) be the set of \(a\in[0,1]\) for which there is a piecewise smooth
Hamiltonian flow \(\Psi_s\) on \([0,a]\), generated by Hamiltonians supported
in \(B\) and vanishing at \(0\), such that for every \(s\in[0,a]\) the map
\(F_s=\Psi_s\circ P^{(0)}\) agrees with \(Q_s\) near \(0\) and has no other
fixed point in \(D\). Since \(Q_0=P^{(0)}\), we have \(0\in S\).

Choose \(\Delta>0\) so that \(e^{L\Delta}-1<c\), with \(c\) from Step~2
and \(L\) from Step~3. Fix \(a\in S\) and set \(b=\min\{a+\Delta,1\}\).
We claim that \(b\in S\). Choose a neighborhood \(U\subset B_\rho\)
of \(0\) on which \(F_a=Q_a\).
Take \(0<R<\rho\) so small that \(B_R\subset B\cap F_a(U)\).
For \(s\in[a,b]\), define \(F_s\) by postcomposing \(F_a\) with the
Hamiltonian flow of \(\chi_R K_s\) from time \(a\) to time \(s\).

We show that \(F_s\) has no nonzero fixed point in \(D\) for any \(s\in[a,b]\).
Fix \(x\in D\setminus\{0\}\) and put \(y=F_a(x)\). If \(y\notin B_R\),
the cutoff flow fixes \(y\), so \(F_s(x)=y\ne x\). If \(y\in B_R\),
then \(B_R\subset F_a(U)\) and injectivity of \(F_a\) give \(x\in U\).
Thus \(y=Q_a(x)\ne0\), and Step~2 gives \(|x-y|\ge c|y|\).
The curve \(s\mapsto F_s(x)\) starts at \(y\) and satisfies
\(\frac{d}{ds}F_s(x)=X_{\chi_R K_s}(F_s(x))\).
Its speed is at most \(L|F_s(x)|\) by Step~3, so Gr\"onwall's inequality
gives \(|F_s(x)|\le e^{L(s-a)}|y|\). Integrating the speed, we obtain
\[
 \begin{aligned}
 |F_s(x)-y| &\le \int_a^s L|F_u(x)|\,du
             \le |y|\int_a^s Le^{L(u-a)}\,du\\
            &= (e^{L(s-a)}-1)|y| < c|y| \le |x-y|
 \end{aligned}
\]
for every \(s\in[a,b]\), since \(s-a\le\Delta\). Hence \(F_s(x)\ne x\).

It remains to show that \(F_s=Q_s\) near \(0\). For every \(x\) in the smaller neighborhood \(U\cap B_{R/(2M)}\), we have \(|Q_s(x)|\le M|x|<R/2\) for all \(s\in[a,b]\).
Since \(\chi_R\equiv1\) on \(B_{R/2}\),
$ \tfrac{d}{ds}Q_s(x)=X_{\chi_R K_s}(Q_s(x))$ and \(Q_s(x)\) solves the cutoff equation that defines \(F_s(x)\).
Both curves start at \(Q_a(x)=F_a(x)\), so uniqueness gives
\(F_s(x)=Q_s(x)\) for every \(s\in[a,b]\).

Hence \(b=\min\{a+\Delta,1\}\in S\). Since \(0\in S\) and \(\Delta\) is
independent of \(a\) and \(R\), finitely many applications give \(1\in S\).
Thus \(F_1=Q_1=P^{(1)}\) near \(0\), and the origin remains nondegenerate
because \(F_s=Q_s\) near \(0\) at every time.
The resulting isotopy is first only piecewise smooth. Reparametrize its pieces to be constant near their endpoints. They then join smoothly and give the same desired time-one map.
\end{proof}

\Needspace{8\baselineskip}
\begin{lemma}[Local model at a vertex]\label{localmodel}
Let \(d\ge3\) and \(1\le i\le 2d-2\) be integers. On
\((\R^{2d},\omega_0)\) there exist a nondegenerate quadratic form \(g\)
of Morse index \(i\), a linear symplectic flow \(L^t\), and a vector
\(u\ne0\) with the following properties. Write \(L=L^1\).
\renewcommand{\theenumi}{\roman{enumi}}
\renewcommand{\labelenumi}{(\theenumi)}
\begin{enumerate}
\item\label{localmodel-flow} The flow \(L^t\) preserves \(g\), and
\(\operatorname{sign}\det(I-L)=(-1)^i\). If \(i\ge2\), then \(L^t=\phi_g^t\).
\item\label{localmodel-ray} The ray through \(u\) lies in \(g^{-1}(0)\),
\(X_g(u)\notin\R u\), and \(\omega_0(u,Lu)=0\).
\item\label{localmodel-basis} The vectors \(u,Lu,L^2u,L^3u\) form a basis of an
\(L^t\)-invariant four-plane.
\end{enumerate}
\end{lemma}

\begin{proof}
\textbf{Case \(i\ge2\).} Choose \(\pi<\alpha<\beta<2\pi\) with
\(\sin\alpha/\alpha=\sin\beta/\beta\). In Darboux coordinates
\((z,w,\xi)\in\mathbb C^2\times\R^{2d-4}\), set
\(g(z,w,\xi)=\tfrac12(\alpha|z|^2-\beta|w|^2)+q(\xi)\),
where \(q\) is a small nondegenerate quadratic form of Morse index
\(i-2\). Such a form exists since \(0\le i-2\le 2d-4\).
The \(w\)-plane contributes two additional negative directions, so \(g\)
has Morse index \(i\).

\noindent\emph{(\ref{localmodel-flow})} Set
\(L^t=\phi_g^t\colon\R^{2d}\to\R^{2d}\), so \(g\circ L^t=g\).
The flow preserves the four-plane \(\{\xi=0\}\), on which
\(L^t(z,w,0)=(e^{-\mathrm{i}\alpha t}z,e^{\mathrm{i}\beta t}w,0)\).
Since \(q\) has Morse index \(i-2\), we have
\(\operatorname{sign}\det(I-L)=(-1)^{i-2}=(-1)^i\).
Indeed, both rotation factors are positive, and for small \(q\) the remaining
factor \(\det(I-\phi_q^1)\) has the sign of \(\det(\operatorname{Hess}q)\).

\noindent\emph{(\ref{localmodel-ray})} Take \(u=(\sqrt\beta,\sqrt\alpha,0)\).
Then \(g(su)=s^2g(u)=0\) for \(s\ge0\), and
\(\omega_0(u,Lu)=-\beta\sin\alpha+\alpha\sin\beta=0\).
Differentiating \(L^tu\) at \(t=0\) gives
\(X_g(u)=(-\mathrm{i}\alpha\sqrt\beta,\mathrm{i}\beta\sqrt\alpha,0)\notin\R u\).

\noindent\emph{(\ref{localmodel-basis})} On the invariant four-plane
\(E=\{\xi=0\}\), \(L\) has four distinct eigenvalues
\(e^{\pm\mathrm{i}\alpha},e^{\pm\mathrm{i}\beta}\), and \(u\) has a
nonzero component in each eigenspace. The Vandermonde determinant then
shows that \(u,Lu,L^2u,L^3u\) form a basis of \(E\).

\smallskip\noindent\textbf{Case \(i=1\).} Take Darboux coordinates
\((q,p,z)\in\R^2\times\mathbb C^{d-1}\) and set \(g=qp+\tfrac12|z|^2\).

\noindent\emph{(\ref{localmodel-flow})} With \(r=1+\sqrt2\), set
\(K(q,p,z)=(\log r)qp+\tfrac{\pi}{4}|z|^2\). Its Hamiltonian flow
\(L^t=\phi_K^t\) is
$ L^t(q,p,z)=(r^tq,r^{-t}p,e^{-\pi\mathrm{i}t/2}z)$.
Thus \(g \circ L^t = g\) and \(\det(I-L)=(1-r)(1-r^{-1})2^{d-1}<0\).

\noindent\emph{(\ref{localmodel-ray})} Fix a unit vector
\(\zeta\in\mathbb C^{d-1}\). For \(u=(1,-1,\sqrt2\,\zeta)\), \(g(su)=s^2g(u)=0\) for \(s\ge0\) and
\(\omega_0(u,Lu)=r-r^{-1}-2=0\).
Since \(X_g(q,p,z)=(q,-p,-\mathrm{i}z)\),
\(X_g(u)=(1,1,-\mathrm{i}\sqrt2\,\zeta)\notin\R u\).

\noindent\emph{(\ref{localmodel-basis})} The flow \(L^t\) preserves
the four-plane \(E=\R^2\times\mathbb C\zeta\) on which \(L\) has the
four distinct eigenvalues \(r,r^{-1},\mathrm{i},-\mathrm{i}\), and \(u\)
has a nonzero component in each complex eigenspace. The same
argument gives a basis \(u,Lu,L^2u,L^3u\) of \(E\).
\end{proof}

\Needspace{10\baselineskip}
\subsection{Embedding the trees and filling the edge discs}

We first record an extension lemma for functions defined near the vertices of an embedded graph.

\begin{lemma}[Extension from vertex neighborhoods]\label{vertex-extension}
Let \(\mathcal T\) be a finite graph embedded in a symplectic manifold
\((X^{2d},\omega)\), \(d\ge2\), with vertex set \(\mathcal V\) and smooth
edges regular up to their endpoints. Suppose each vertex \(v\in\mathcal V\) has a
neighborhood \(U_v\) and a smooth function \(g_v\colon U_v\to\R\) such that
\[
 g_v|_{\mathcal T\cap U_v}=0,\qquad \Crit(g_v)=\{v\},
\]
and \(X_{g_v}\) is nowhere tangent to any open edge in \(U_v\).
Then, there is a smooth function \(G\) on a neighborhood of \(\mathcal T\) such that
\[
 G=g_v\ \text{near each }v,\qquad G|_{\mathcal T}=0,\qquad \Crit(G)=\mathcal V,
\]
and \(X_G\) is nowhere tangent to any open edge.
\end{lemma}

\begin{proof}
Shrink the neighborhoods \(U_v\) so that they are pairwise disjoint.
For each \(v\), choose a smooth function \(\chi_v\) compactly supported
in \(U_v\) and equal to one near \(v\). Extend each product \(\chi_v g_v\)
by zero to \(X\), and set
\[
 F=\sum_{v\in\mathcal V}\chi_v g_v.
\]
Near \(v\), we have \(\chi_v=1\) and \(\chi_w=0\) for \(w\ne v\), so
\(F=g_v\). Each summand vanishes on \(\mathcal T\cap U_v\) by hypothesis
and on \(\mathcal T\setminus U_v\) by extension by zero. Thus
\(F|_{\mathcal T}=0\).
Along each open edge \(e\) of $\mathcal T$, the identity \(F|_e=0\) gives
\(dF_x\in N_x^*e=\operatorname{Ann}(T_xe)\) for \(x\in e\).
The symplectic form identifies \(T_xe\) with the line
\[
\ell_{e,x}=\omega_x(T_xe,\cdot)\subset N_x^*e,
\]
so \(X_F\) is tangent
to \(e\) exactly where \(dF\) meets \(\ell_e\). Since \(F=g_v\) near each endpoint \(v\) and since \(X_{g_v}\) is nowhere tangent to the open edge $e$ there,
\(dF\) avoids \(\ell_e\) near both ends. Apply relative transversality
for sections~\cite{Hirsch} to the section \(x\mapsto dF_x\) of \(N^*e\),
with \(\ell_e\subset N^*e\) as the target submanifold. Since
\(dF_x\notin\ell_{e,x}\) near both ends, the perturbation can be
supported in the interior of the edge. The resulting section \(\alpha_e\)
is transverse to \(\ell_e\) and agrees with \(dF\) near both ends. Since
\(N^*e\) has rank \(2d-1\), the line subbundle has codimension
\(2d-2>1\), so \(\alpha_e\) misses \(\ell_e\).

Since \(\alpha_e=dF\) near both ends of \(e\), the conormal field
\(\delta_e=\alpha_e-dF\) has compact support in \(e\). Around these
supports choose pairwise disjoint tubes, each avoiding the vertices
and the other edges. In tubular coordinates \((s,z)\), with \(s\) along the edge and \(z=0\) on the edge, define
$ h_e(s,z)=\chi_e(s,z)\,\delta_e(s)(z)$,
where \(\chi_e\) is supported in the tube and equals one near
\(\supp\delta_e\). Extend \(h_e\) by zero. Along \(z=0\), we have
\(h_e=0\) and \(dh_e=\delta_e\).
Now, we set $$G=F+\sum_e h_e.$$
Each \(h_e\) vanishes on \(\mathcal T\) and is supported away from the vertices. Thus \(G|_{\mathcal T}=0\) and \(G=g_v\) near each vertex \(v\).
Along an open edge $e$, we have
$dG_x=dF_x+\delta_e(x)=\alpha_e(x)\notin\ell_{e,x}$.
Thus \(X_G(x)\notin T_xe\) and \(dG_x\ne0\). Since
\(\Crit(g_v)=\{v\}\), shrinking the neighborhood of \(\mathcal T\) gives
\(\Crit(G)=\mathcal V\).
\end{proof}

Let \(H\colon[0,1]\times X\to\R\) be any smooth Hamiltonian with stationary
points \(v,w\). Let
\(C\colon[0,1]\to X\) be an oriented arc from \(v\) to \(w\).
A return square is a smooth map
\(W\colon[0,1]^2\to X\) satisfying
\[
 W(s,0)=C(s),\quad W(s,1)=\phi_H^1(C(s)),\quad W(0,t)=v,\quad W(1,t)=w.
\]
Its suspension \(U_W(s,t)=\phi_H^t(W(s,1-t))\) descends to the cylinder
\([0,1]\times S^1\) since \(U_W(s,0)=U_W(s,1)=\phi_H^1(C(s))\).
The end circles map to \(v\) and \(w\) by stationarity. Collapsing each
to a point gives a sphere map \(U_W\colon S^2\to X\), with domain oriented by \(ds\wedge dt\).
Let \([U_W]\in\pi_2(X)\) denote the homotopy class of the suspension sphere.
If \(W\) parametrizes an embedded disc \(D\subset X\), write \(U_D:=U_W\).
The signed areas satisfy
\begin{equation}\label{area}
 \int_{[0,1]^2}W^*\omega+\omega([U_W])=a_v(H)-a_w(H).
\end{equation}

For the proof below, we use the particular return square
$ W^0(s,t)=(\phi_H^{1-t})^{-1}\bigl(\phi_H^1(C(s))\bigr)$.
It has the same boundary values as \(W\). Its suspension
\(U_{W^0}(s,t)=\phi_H^1(C(s))\) depends only on $s$, so
\([U_{W^0}]=0\) in \(\pi_2(X)\). Thus, its Chern number vanishes,
and \eqref{area} gives
\[
 \int_{[0,1]^2}(W^0)^*\omega=a_v(H)-a_w(H).
\]

\Needspace{7\baselineskip}
We now prepare the vertices and edges of a \emph{forest}, a graph whose
connected components are trees.

\begin{prop}[Preparing a forest]\label{discs}
Let \(H_*\) be a Hamiltonian on \((X^{2d},\omega)\), \(d\ge3\), whose
time-one fixed set \(\mathcal V\) consists of finitely many stationary,
nondegenerate points. Let \(a_v=a_v(H_*)\) and \(\mu_v\) be their constant-cap
actions and gradings. Let \(\mathcal T\) be a forest on \(\mathcal V\)
and choose an orientation for each edge. Assume there are integers
\(j_v\), one for each vertex $v\in\mathcal V$, satisfying the following conditions.
\begin{enumerate}[label=(\arabic*),ref=(\arabic*),leftmargin=2em,topsep=3pt,itemsep=1pt,parsep=0pt]
\item\label{discs-periods} 
For each edge \(e:v\to w\), there is a class \(A_e\in\pi_2(X)\) such that
\(\omega(A_e)=a_v-a_w\) and \(c_1(A_e)=j_v-j_w\).
\item\label{discs-indices}
For each vertex \(v\), one has \(i_v:=\mu_v+d-2j_v\in[1,2d-2]\).
\end{enumerate}
Then, there is an embedding \(\mathcal T\hookrightarrow X\) fixing \(\mathcal V\) pointwise.
Identifying \(\mathcal T\) with its image under this embedding, we have the following.
\begin{enumerate}[label=(\alph*),ref=(\alph*),leftmargin=2em,topsep=3pt,itemsep=1pt,parsep=0pt]
\item\label{discs-hamiltonian}
One can append a Hamiltonian isotopy to the flow of \(H_*\) so that the
resulting Hamiltonian \(H\) satisfies \(\Fix(\phi_H^1)=\mathcal V\).
Each vertex \(v\) remains stationary and nondegenerate
with action \(a_v\) and grading \(\mu_v\).
\item\label{discs-vertices}
There is a Morse function \(G\) on a neighborhood of \(\mathcal T\) such that
\(G|_{\mathcal T}=0\) and \(\Crit(G)=\mathcal V\). Each vertex \(v\) has
Morse index \(i_v\), and \(X_G\) is nowhere tangent to any open edge of $\mathcal T$.
In Darboux coordinates centered at each \(v\), \(G\) is a quadratic form
and the incident edges agree near \(v\) with pairwise distinct rays.
\item\label{discs-edges}
\begin{minipage}[t]{.62\linewidth}
The intersection of \(\mathcal T\) with its image \(\phi_H^1(\mathcal T)\) is precisely
the vertex set \(\mathcal V\).
Each edge \(C_e\) of \(\mathcal T\), oriented from \(v\) to \(w\), and its image
\(\phi_H^1(C_e)\) together bound an embedded disc \(D_e\) with corners at \(v,w\),
smooth elsewhere, satisfying
\[
 \int_{D_e}\omega=0,\qquad c_1(TX)[U_{D_e}]=j_v-j_w.
\]
\end{minipage}\hfill
\raisebox{\dimexpr\ht\strutbox-\height-.65\baselineskip\relax}{%
  \includegraphics[width=.36\linewidth]{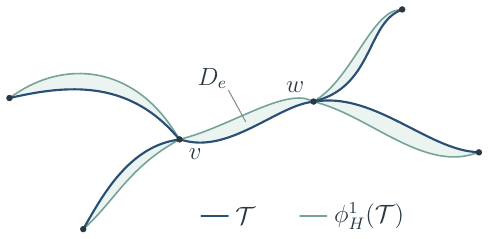}}
\end{enumerate}
\end{prop}

\begin{proof}
By hypothesis~\ref{discs-indices}, Lemma~\ref{localmodel} gives a local model
\((g_v,L_v^t,u_v)\) of index \(i_v\) at each vertex \(v\). Write \(L_v=L_v^1\).
Since \(i_v=\mu_v+d-2j_v\),
\[
 \operatorname{sign}\det(I-D\phi_{H_*}^1(v))
 =(-1)^{\mu_v+d}=(-1)^{i_v}=\operatorname{sign}\det(I-L_v).
\]
Choose pairwise disjoint Darboux balls \(B_v\) centered at the vertices.
By Lemma~\ref{germ}, choose \(K_v\) supported in \(B_v\) so that its flow
fixes \(v\) and \(\phi_{K_v}^1\circ\phi_{H_*}^1=L_v\) near \(v\).
Since \(K_v(t,v)=0\), the action remains \(a_v(H_*)\), and since \(v\)
stays nondegenerate throughout the modification, its grading remains \(\mu_v\).
Let \(H\) be the resulting concatenation.
Then \(\Fix(\phi_H^1)=\mathcal V\) and \(\phi_H^1=L_v\) on a smaller ball
\(U_v\subset B_v\) at each vertex.

Fix a vertex \(v\) and write \(R_v(t)=\R_{\ge0}L_v^t u_v\).
By item~(\ref{localmodel-basis}) of Lemma~\ref{localmodel}, the rays
through \(u_v\) and \(L_vu_v\) have different directions. By continuity,
there is an interval \(I\) about zero such that \(R_v(s)\ne L_vR_v(t)\)
for all \(s,t\in I\). Choose pairwise distinct rays $$R_{v,e}=R_v(t_{v,e})$$
with \(t_{v,e}\in I\), one for each edge \(e\) incident to \(v\).
For each edge \(e\) with endpoints \(v\) and \(w\), choose an arc \(C_e\)
joining them that agrees with \(R_{v,e}\) near \(v\) and with
\(R_{w,e}\) near \(w\), and whose interior avoids \(\mathcal V\).
Since \(\Fix(\phi_H^1)=\mathcal V\) and \(1+1<2d\), relative general
position~\cite{Hirsch} allows us to perturb the arcs, keeping their
prescribed end segments fixed, to obtain an embedding of \(\mathcal T\) such that
\(\mathcal T\cap\phi_H^1(\mathcal T)=\mathcal V\) as required in~\ref{discs-edges}.
Next, shrink each \(U_v\) so that
\[
 \mathcal T\cap U_v=\{v\}\cup\bigcup_{e\ni v}(R_{v,e}\cap U_v),
\]
where the union runs over the edges incident to \(v\). 
We include \(\{v\}\) so that the formula also holds at isolated vertices.
By Lemma~\ref{localmodel},
$
 g_v|_{\mathcal T\cap U_v}=0$, $ \Crit(g_v)=\{v\}$,
and \(X_{g_v}\) is nowhere tangent to any open edge in \(U_v\). Therefore, 
Lemma~\ref{vertex-extension} gives \(G\) as in~\ref{discs-vertices}.
After shrinking \(U_v\) further, we have \(G=g_v\) on \(U_v\).
If \(i_v\ge2\), Lemma~\ref{localmodel}(\ref{localmodel-flow}) also gives
\(\phi_H^1=L_v=\phi_G^1\) there.

Finally, we construct the discs \(D_e\).
Fix an oriented edge \(e:v\to w\) and take \(A_e\) as in hypothesis~\ref{discs-periods}.
Taking \(C=C_e\) in the construction following \eqref{area} gives a return
square \(W_e^0\) of signed area \(a_v-a_w=\omega(A_e)\) with null suspension.
Insert a sphere representing \(-A_e\) in the interior of \(W_e^0\) to obtain
a return square \(W_e\) of signed area zero. In the suspension
\(U_{W_e}(s,t)=\phi_H^t(W_e(s,1-t))\), the substitution \(t\mapsto 1-t\)
reverses the orientation of the return square. Thus inserting \(-A_e\) adds
\(A_e\) to the suspension class. Since \(U_{W_e^0}\) is null-homotopic,
\([U_{W_e}]=A_e\). In particular, \(c_1(TX)[U_{W_e}]=c_1(A_e)=j_v-j_w\).

The two nonconstant sides of \(W_e\) parametrize the embedded loop
\(C_e\cup\phi_H^1(C_e)\). Choose an embedded collar of this loop
that agrees near each \(z\in\{v,w\}\) with the flat sector between
\(R_{z,e}\) and \(L_zR_{z,e}\). These rays have linearly independent
directions by Lemma~\ref{localmodel}(\ref{localmodel-basis}), so the sector
has a corner at \(z\). Homotope the disc map induced by \(W_e\)
relative to its boundary to agree with this collar.
It remains to realize the relative homotopy class of \(W_e\) by an embedded
disc. A pair of distinct points in the disc depends on \(2+2\) parameters,
while equality of their images imposes \(2d\) conditions. Since \(2+2<2d\),
relative general position~\cite{Hirsch} with the collar fixed gives an embedded
disc \(D_e\) with the prescribed corners and the same signed area and
suspension Chern number. Thus \(\int_{D_e}\omega=0\) and
\(c_1(TX)[U_{D_e}]=j_v-j_w\), as desired.
\end{proof}

\Needspace{13\baselineskip}
\subsection{Merging the vertices of a forest}

\begin{lemma}[Hamiltonian transport with a prescribed germ]\label{arc-transport}
Let \(\beta_t\) be an isotopy of embedded arcs with fixed end collars in a
symplectic manifold \((X,\omega)\) of dimension \(2d\ge4\). Let \(g\) be
a symplectic germ along \(\beta_0\) with \(g\circ\beta_0=\beta_1\) and
\(g=\id\) near the collars. Write \(\beta(s,t)=\beta_t(s)\).
Assume that \(\int_{[0,1]^2}\beta^*\omega=0\) and that there are symplectic bundle maps
\[
 A_t\colon\beta_0^*TX\longrightarrow\beta_t^*TX,\qquad A_0=\id,\quad A_1=Dg,
\]
depending smoothly on \(t\) and equal to \(\id\) on the collars.

Then there is a Hamiltonian isotopy \(k_t\), fixed near the endpoints,
with \(k_1=g\) near \(\beta_0\). The strips \((s,t)\mapsto k_t(\beta_0(s))\)
and \(\beta\) are homotopic with their common boundary fixed.
The Hamiltonian generating \(k_t\) may be supported
in any prescribed neighborhood of the trace between the collars.
\end{lemma}

\noindent\makebox[\linewidth][c]{%
\begin{minipage}[c]{.32\linewidth}
\includegraphics[width=\linewidth]{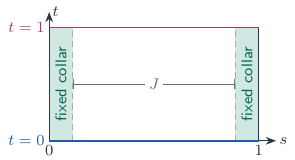}
\end{minipage}\hspace{.06\linewidth}%
\begin{minipage}[c]{.52\linewidth}
\includegraphics[width=\linewidth]{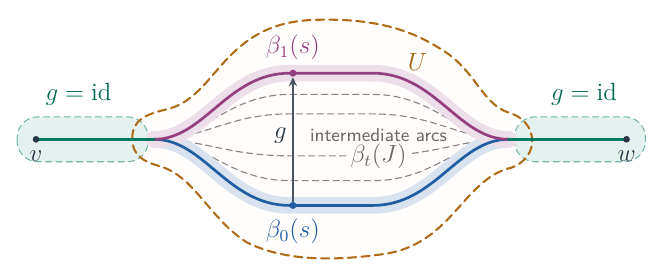}
\end{minipage}}\par

\begin{proof}
Let \(J\) be the closed interval between the end collars and \(U\) the
prescribed neighborhood of \(\bigcup_t\beta_t(J)\).
Reparametrize \(\beta_t\) to be stationary near \(t=0,1\).
The cumulative area \(E(t)=\int_{[0,t]\times[0,1]}\beta^*\omega\), oriented by \(dt\wedge ds\),
then vanishes near both time endpoints since \(E(0)=E(1)=0\).
On a subinterval \(I\subset\operatorname{int}J\), choose a smoothly varying
family of Darboux charts \(\psi_t\) with image in \(U\) such that
\(\psi_t(s,0,\ldots,0)=\beta_t(s)\)
and \(\psi_t^*\omega=\sum_j dx_j\wedge dy_j\)~\cite[Exercises~3.4.19--3.4.20]{MS}.
Take a bump \(\chi\) supported in the interior of \(I\) with
\(\int_I\chi^2\,ds=1\), and \(h\in C_c^\infty(0,1)\) equal to one on \(\supp E\).
For \(s\in I\), define \(\widetilde\beta_t(s)\) in the chart \(\psi_t\) by \(x_1=s\),
\[
 x_2=N^{-1/2}h(t)\chi(s)\cos(Ns),\qquad
 y_2=-2N^{-1/2}E(t)\chi(s)\sin(Ns),
\]
and all remaining coordinates zero. For \(s\notin I\), set
\(\widetilde\beta_t(s)=\beta_t(s)\).

\smallskip\noindent\makebox[\linewidth][c]{%
  \includegraphics[width=.90\linewidth]{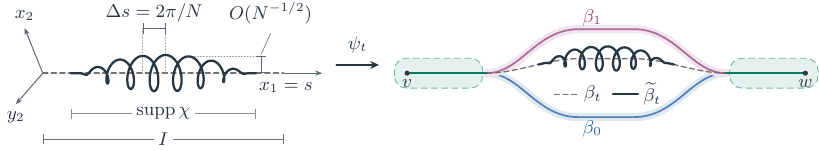}}\par\smallskip

\noindent For large \(N\), the graph over \(\supp\chi\) stays in a tube
disjoint from \(\beta_t([0,1]\setminus I)\) for all \(t\).
At fixed \(t\), radial interpolation in the \((x_2,y_2)\)-plane sweeps signed area
\[
\begin{aligned}
\frac12\int_I (x_2\,\partial_s y_2-y_2\,\partial_s x_2)\,ds
&=-\frac{h(t)E(t)}{N}\int_I N\chi^2
  \bigl(\cos^2(Ns)+\sin^2(Ns)\bigr)\,ds\\
&=-h(t)E(t)\int_I\chi^2\,ds=-E(t).
\end{aligned}
\]
It fixes the strip boundary, so the corrected arc \(\widetilde\beta_t\)
has the same relative trace class and, by Stokes' theorem, cumulative
area \(\widetilde E(t)=0\) for every \(t\).

Let \(P_t(s)\) denote parallel transport along the radial path from \(\beta_t(s)\)
to \(\widetilde\beta_t(s)\) for a symplectic connection. Replacing
\((\beta_t,A_t)\) by \((\widetilde\beta_t,P_tA_t)\) if necessary, we may assume
\(\int_{[0,t]\times[0,1]}\beta^*\omega=0\) for every \(t\). We still have \(A_0=\id\), \(A_1=Dg\), and \(A_t=\id\) on the collars.

Choose a symplectic bundle isomorphism
\(\Theta\colon\beta_0^*TX\xrightarrow{\cong}[0,1]\times\R^{2d}\)
whose fiber map \(\Theta_s\colon T_{\beta_0(s)}X\to\R^{2d}\) sends
\(\partial_s\beta_0(s)\) to \(e_1=(1,0,\ldots,0)\).
On
\(Q=[0,1]_s\times[0,1]_t\), define
\[
 v\colon Q\to\R^{2d}\setminus\{0\},\qquad
 v(s,t)=\Theta_s\!\left(A_t(s)^{-1}\partial_s\beta_t(s)\right).
\]
Let \(K\) be the union of \(\partial Q\) and the end collars. Since \(v=e_1\) on \(K\), it induces a based map on \(Q/K\cong S^2\), which is based null-homotopic because \(\pi_2(\mathbb R^{2d}\setminus\{0\})=0\). Lift a homotopy from the constant map \(e_1\) to \(v\) through the first-column projection \(p\colon\operatorname{Sp}(2d,\mathbb R)\to\mathbb R^{2d}\setminus\{0\}\), \(p(M)=Me_1\). Choose the lift to start at the identity and remain equal to the identity on \(K\). Its endpoint \(B\colon Q\to\operatorname{Sp}(2d,\mathbb R)\) satisfies \(B(s,t)e_1=v(s,t)\) and \(B|_K=\mathrm{id}\).

In Riemannian normal coordinates on a tube \(T\) around \(\beta_0\), define
\[
 F_t\bigl(\exp_{\beta_0(s)}n\bigr)
 =\exp_{\beta_t(s)}\!\bigl(A_t(s)\Theta_s^{-1}B(s,t)\Theta_s n\bigr).
\]
The defining formula gives \(DF_t|_{\beta_0(s)}=A_t(s)\Theta_s^{-1}B(s,t)\Theta_s\) on normal vectors. It holds on the tangent line as well, by \(F_t\circ\beta_0=\beta_t\) and \(B(s,t)e_1=v(s,t)\).
Thus \(DF_t\) is symplectic along $\beta_0$.

Choose \(t_0<1\) so that \(\beta_t=\beta_1\) for \(t\in[t_0,1]\), and let
\(\rho\) be a smooth cutoff equal to zero for \(t\le t_0\) and to one near
\(t=1\). On \([t_0,1]\), add \(\rho(t)(g-F_1)\) to \(F_t\) in target
exponential coordinates. Since \(F_1\) and \(g\) agree to first order along
\(\beta_0\), this preserves the differential there. By compactness, the modified maps, still denoted by \(F_t\), embed a common tube \(T\), with \(F_0=\mathrm{id}\), \(F_1=g\), and \(F_t=\mathrm{id}\) on the collar tubes.

The forms \(F_t^*\omega\) and \(\omega\) agree on \(T_xX\) at every point \(x\) of \(\beta_0\). By the relative Moser theorem with parameter \(t\), there is a smaller tube \(T'\subset T\) and a smooth family of embeddings \(\varphi_t\colon T'\hookrightarrow T\) fixing \(\beta_0\) pointwise and satisfying \(\varphi_t^*(F_t^*\omega)=\omega\). Hence
\[
f_t:=F_t\circ\varphi_t\colon T'\hookrightarrow X
\]
is symplectic and satisfies \(f_t(\beta_0(s))=\beta_t(s)\). Since \(F_t^*\omega=\omega\) on the collar tubes for all \(t\) and on the whole tube at \(t=0,1\), we may choose \(\varphi_t\) to be the identity there. Thus \(f_t\) is the identity on the collar tubes, with \(f_0=\mathrm{id}\) and \(f_1=g\).

Set \(V_t=\partial_t f_t\circ f_t^{-1}\) on \(f_t(T')\), and \(\iota_{V_t}\omega\) is closed. On this contractible tube, let \(H_t\) be the primitive of \(\iota_{V_t}\omega\) normalized by \(H_t(\beta_t(0))=0\). Since \(V_t=0\) on the collar tubes, \(H_t\) is constant on each. Differentiating \(f_t(\beta_0(s))=\beta_t(s)\) in \(t\) gives \(V_t(\beta_t(s))=\partial_t\beta_t(s)\). Thus
\[
H_t(\beta_t(1))-H_t(\beta_t(0))
=\int_{\beta_t}dH_t
=\int_0^1\omega(\partial_t\beta_t,\partial_s\beta_t)\,ds
=\frac{d}{dt}\int_{[0,t]\times[0,1]}\beta^*\omega
=0.
\]
Choose cutoffs \(\chi_t\in C_c^\infty(U\cap f_t(T'))\), smooth in \(t\) and equal to one near \(\beta_t(J)\). Since \(H_t=0\) on both collar tubes, the zero extension of \(\chi_tH_t\) still generates \(V_t\) near \(\beta_t\). Its flow \(k_t\) thus agrees with \(f_t\) near \(\beta_0\), so \(k_1=g\) there and \(k_t\circ\beta_0=\beta_t\). 
\end{proof}

\begin{prop}[Merging a forest]\label{forest-merger}
Under the hypotheses of Proposition~\ref{discs}, choose a root \(o_T\)
in each tree \(T\) of \(\mathcal T\). Then \((X,\omega)\) admits a Hamiltonian
diffeomorphism whose fixed points are precisely the roots \(o_T\).
\end{prop}

\begin{proof}
Let \(\phi_H^1\) be the time-one map from Proposition~\ref{discs}\ref{discs-hamiltonian}
and \(G\) the Morse function from Proposition~\ref{discs}\ref{discs-vertices}.
After shrinking the neighborhood of \(\mathcal T\), extend \(G\) smoothly to \(X\).

\medskip
\Needspace{4\baselineskip}
\noindent\textbf{Step~1. Match the return near each vertex.}\par\nobreak\noindent
We claim that \(\phi_G^a(\mathcal T)\cap\mathcal T=\mathcal V\) for all
sufficiently small \(a>0\). Indeed, outside the vertex neighborhoods
this follows from compactness and the nontangency
of \(X_G\) to the open edges. In the Darboux charts of
Proposition~\ref{discs}\ref{discs-vertices}, \(G\) is quadratic, so
\(X_G\) is linear and its flow sends rays to rays. Moreover, by nontangency,
each incident ray changes direction for small positive time. By angular
separation, its image misses the other incident rays away from the vertex.

We next claim that for all sufficiently small \(a>0\) and every vertex \(v\),
\[
 \operatorname{sgn}\det(I-D\phi_H^1(v))
 =(-1)^{\mu_v+d}
 =(-1)^{i_v}
 =\operatorname{sgn}\det(I-D\phi_G^a(v)).
\]
Indeed, Proposition~\ref{discs}\ref{discs-hamiltonian} gives \(v\) grading
\(\mu_v\) for the \(H\)-flow, so the determinant formula~\cite[Prop.~35(7)]{Gutt}
gives the first equality.
For the last equality, Proposition~\ref{discs}\ref{discs-vertices} says that
\(G\) is quadratic near \(v\) with Morse index \(i_v\). By the signature
formula~\cite[Prop.~35(6)]{Gutt}, the path \(t\mapsto D\phi_G^{at}(v)\),
\(0\le t\le1\), has Conley--Zehnder index
\(-\tfrac12\operatorname{sign}(\operatorname{Hess}_v G)=i_v-d\).
Thus, by the
determinant formula, \(\operatorname{sgn}\det(I-D\phi_G^a(v))=(-1)^{i_v}\).

Choose disjoint target balls about the vertices whose preimages under
\(\phi_H^1\) lie in the vertex charts. Since the determinant signs agree,
Lemma~\ref{germ} gives a Hamiltonian \(K_t\) supported in these balls
and vanishing on \(\mathcal V\) such that \(\phi_K^1\circ\phi_H^1\) has
fixed set \(\mathcal V\) and agrees with \(\phi_G^a\) near each vertex.

\medskip
\Needspace{4\baselineskip}
\noindent\textbf{Step~2. Match the return on a neighborhood of the forest.}\par\nobreak\noindent

Let \(F_t\) be the concatenated \(H\)- and \(K\)-flows, with \(F=F_1=\phi_K^1\circ \phi_H^1\).
After a small perturbation of \(K_t\) supported away from the
vertex neighborhoods, we may assume that each open-arc image
$F(C_e^\circ)$ misses
\(\mathcal T\) and the target arcs \(\phi_G^a(C_{e'})\) for \(e'\ne e\).
We still have \(\Fix(F)=\mathcal V\).
Fix an edge \(C=C_e\) oriented from \(v\) to \(w\).

The germ
\(g=\phi_G^a\circ F^{-1}\) along \(F(C)\) is the identity near both endpoints by Step~1.
Using the disc $D_e$ from Proposition~\ref{discs}\ref{discs-edges}, we consider the strip
\begin{equation}\label{edge-strip}
 F(C)=\phi_K^1(\phi_H^1(C))\xrightarrow{\text{reverse }K\text{-flow}}\phi_H^1(C)
 \xrightarrow{\text{across }D_e}C\xrightarrow{G\text{-flow}}\phi_G^a(C).
\end{equation}
\noindent\begin{minipage}[c]{.65\linewidth}
Keeping the boundary fixed, interpolate in the vertex charts to give all arcs
common end collars. Since \(2d>3\), relative transversality~\cite{Hirsch}
gives an isotopy \(\beta_t\) of embedded arcs whose trace between the collars
misses the forest and the initial and final arcs of every other edge.
\end{minipage}\hfill
\begin{minipage}[c]{.31\linewidth}
\includegraphics[width=\linewidth]{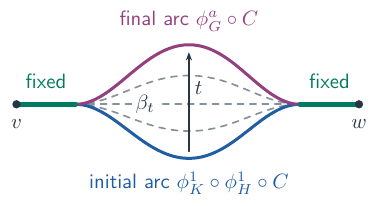}
\end{minipage}\par\smallskip
\noindent The deformation preserves signed area by Stokes' theorem.
For each flow strip, the endpoint Hamiltonian values agree, so its signed area vanishes. The disc \(D_e\) also has zero signed area.

The loop of arcs
\begin{equation}\label{edge-cylinder}
 C \xrightarrow{\;F_t\;} F(C)
   \xrightarrow{\;\beta_t\;} \phi_G^a(C)
   \xrightarrow{\text{reverse }G\text{-flow}} C
\end{equation}
defines a cylinder map \(Z_e\colon[0,1]\times S^1\to X\), where \(Z_e(s,t)\)
is the point at parameter \(s\) on the arc at time \(t\). Collapsing each
boundary circle to a point gives the sphere map \(\Sigma_e\), with domain
oriented by \(ds\wedge dt\).

\smallskip\noindent
\includegraphics[width=\linewidth]{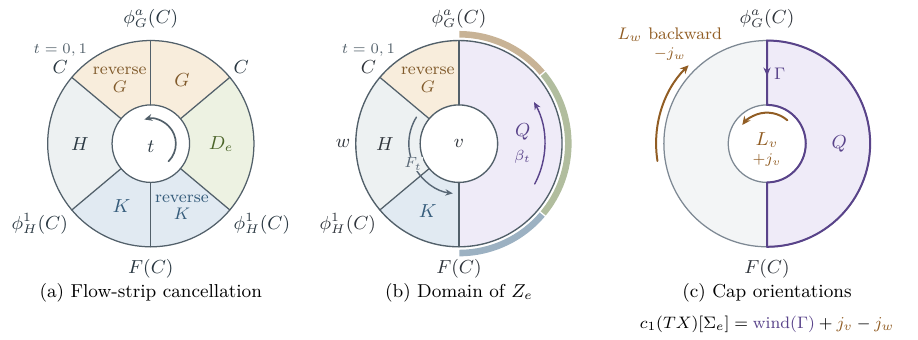}\par\smallskip

\noindent In all three panels, each radial segment of the annulus represents an arc
from \(v\) to \(w\), with time increasing counterclockwise. In panel~(b), the
sector \(Q=[0,1]_s\times[0,1]_t\) parametrizes the isotopy \(\beta_t\).
Its blue, green, and gold rim segments mark the reverse \(K\)-flow, the return
across \(D_e\), and the forward \(G\)-flow in \eqref{edge-strip}. The construction
just after \eqref{edge-strip} deforms this strip, relative to its boundary,
to \((s,t)\mapsto\beta_t(s)\). Panel~(a) traces \eqref{edge-cylinder} with the original
strip in place of \(\beta_t\).
Cancelling the retraced \(K\)- and \(G\)-flows leaves the \(H\)-flow and the
return across \(D_e\), so \([\Sigma_e]=[U_{D_e}]\).

By Lemma~\ref{arc-transport} and the zero-area calculation above, it remains
to construct symplectic bundle maps \(A_t\colon\beta_0^*TX\to\beta_t^*TX\)
with \(A_0=\id\), \(A_1=Dg\), and \(A_t=\id\) on the end collars.
Choose a symplectic trivialization
\(\Theta_{s,t}\colon T_{\beta_t(s)}X\to\R^{2d}\) over \(Q\) by extending
a trivialization along \(\beta_0\) by symplectic parallel transport along
\(t\mapsto\beta_t(s)\). Thus \(\Theta_{s,t}\) is constant in \(t\) on the collars.

In panel~(b), the lower and upper edges of \(Q\) represent \(F(C)\) and
\(\phi_G^a(C)\), respectively. Carry the frame \(\Theta_{s,0}^{-1}\) back
from \(F(C)\) to \(C\) along the \(F\)-flow. From \(C\), traverse the sector
labeled ``reverse \(G\)'' clockwise. In this direction the arc follows the
positive \(G\)-flow to \(\phi_G^a(C)\). Denote the resulting frame on the flow strips by
\(\widehat{\Gamma}\), and extend it constantly in \(t\) along the end collars of \(Q\).
In the trivialization \(\Theta\), its boundary values define the loop
\(\Gamma(s,t)=\Theta_{s,t}\circ\widehat{\Gamma}(s,t)\) on \(\partial Q\),
with the boundary orientation induced by \(ds\wedge dt\).
Since \(D\phi_G^a\circ(DF)^{-1}=Dg\), the matrix on the upper edge is
\(\Gamma(s,1)=\Theta_{s,1}Dg_{\beta_0(s)}\Theta_{s,0}^{-1}\).
On the other three edges of $Q$, \(\Gamma=I\).
It remains to extend \(\Gamma\) to a map \(M\colon Q\to\Sp(2d,\R)\)
equal to \(I\) on the end collars. Such an extension exists precisely when
\(\operatorname{wind}(\Gamma)=0\).

In panel~(c), \(\widehat{\Gamma}\) gives a frame over the entire gray region,
so its relative Chern number is zero. On \(Q\), the relative Chern number
determined by this boundary frame is \(\operatorname{wind}(\Gamma)\).
For \(z\in\{v,w\}\), let \(L_z\) be the concatenation of
\(t\mapsto D(F_t)_z\) and \(t\mapsto D(\phi_G^{a(1-t)})_z\), each
parametrized by \(0\le t\le1\). By Step~1, \(DF_z=D(\phi_G^a)_z\),
so these paths form a loop based at \(I\).
For example, the inner circle in panel~(b) bounds the cap at \(v\), and
traversing it counterclockwise traces \(L_v\) with a pause at \(DF_v\)
along the right semicircle shared with \(Q\). The loop property of the
Conley--Zehnder index~\cite[Prop.~35(5)]{Gutt} gives
\(\operatorname{wind}(L_z)=\tfrac12(\mu_z-(i_z-d))=j_z\).
In panel~(c), the oriented boundary of the inner cap runs counterclockwise,
so it follows \(L_v\) forward and contributes \(+j_v\). The oriented boundary
of the outer cap runs clockwise, so it follows \(L_w\) backward and contributes \(-j_w\). Adding the four contributions gives
\[
 c_1(TX)[\Sigma_e]=\operatorname{wind}(\Gamma)+j_v-j_w.
\]

Since \([\Sigma_e]=[U_{D_e}]\),
Proposition~\ref{discs}\ref{discs-edges} gives \(c_1(TX)[U_{D_e}]=j_v-j_w\).
Hence \(\operatorname{wind}(\Gamma)=0\). Choose a smooth extension
\(M\colon Q\to\Sp(2d,\R)\) with \(M=I\) on the end collars.
Since \(\Theta\) is a symplectic trivialization,
\(A_t(s)=\Theta_{s,t}^{-1}M(s,t)\Theta_{s,0}\) is symplectic.
The family also satisfies \(A_0=\id\), \(A_1=Dg\), and \(A_t=\id\) on the collars as desired.
Therefore,
Lemma~\ref{arc-transport} gives a Hamiltonian diffeomorphism \(k_e\)
that agrees with \(g=\phi_G^a\circ F^{-1}\) near \(F(C_e)\).
Its support can be chosen arbitrarily close to the trace between the collars,
hence disjoint from \(\mathcal T\) and from \(F(C_{e'})\) and
\(\phi_G^a(C_{e'})\) for every \(e'\ne e\). Let \(k\) be the composition of
the \(k_e\) in any order. Then \(k\circ F=\phi_G^a\) near each edge, and
\(k=\id\) near \(\mathcal T\). Set \(P=kFk^{-1}\). Then \(P=\phi_G^a\) on a neighborhood
\(V\) of \(\mathcal T\), and \(\Fix(P)=k(\Fix(F))=k(\mathcal V)=\mathcal V\).

\medskip
\Needspace{4\baselineskip}
\noindent\textbf{Step~3. Shorten the flow time on a fixed neighborhood.}\par\nobreak\noindent
Let \(L\) be a Lipschitz bound for \(X_G\) in a chosen Euclidean embedding.
Use the ambient Euclidean distances on \(X\) and \(X\times X\).
Put \(q=9/8\) and choose \(a>0\) in Steps~1 and~2 so that \(qe^{qLa}<2\).
By Lemma~\ref{short-time-displacement}, if \(|Y-X_G|\le |X_G|/8\), then
every \(Y\)-trajectory \(\gamma\) of duration \(0<T\le a\) satisfies
\begin{equation}\label{forest-short-time}
 |\gamma(T)-\gamma(0)|\ge T(2-qe^{qLa})\,|X_G(\gamma(0))|.
\end{equation}
For this \(a\), Step~2 gives a map \(P\) with \(\Fix(P)=\mathcal V\) and
\(P=\phi_G^a\) on a neighborhood \(V\) of \(\mathcal T\). We seek a
neighborhood \(V'\) of \(\mathcal T\), independent of \(b\), on which the
return time can be shortened to any sufficiently small \(b>0\).

\smallskip\noindent\emph{Perturbing \(P\).}
Choose a neighborhood \(V_0\) of \(\mathcal T\) with \(\overline V_0\subset V\).
Let \(\Delta_a=\{(u,v)\in\mathbb R^2\mid 0\le u\le v\le a\}\) and set
\[
 \mathcal R=\{(\phi_G^u z,\phi_G^v z)\mid (z,u,v)\in\mathcal T\times\Delta_a\}
 \subset X\times X.
\]
Suppose \((x,P(x))\in\mathcal R\) with \(x=\phi_G^u z\in V\) and thus \(P(x)=\phi_G^a x=\phi_G^v z\). Then, \(\phi_G^{a+u-v}z=z\).
The return time \(a+u-v\) lies in \([0,a]\). If it is positive,
\eqref{forest-short-time} gives \(x=z\). If it is zero, then \(u=0\), again giving
\(x=z\). Thus, if \(x\in V\) and \((x,P(x))\in\mathcal R\), then \(x=z\in\mathcal T\).
Conversely, if \(x\in\mathcal T\), taking \(z=x\), \(u=0\), and \(v=a\)
gives \((x,P(x))=(x,\phi_G^a x)\in\mathcal R\). Thus for \(x\in\overline V_0\subset V\),
\((x,P(x))\in\mathcal R\) exactly when \(x\in\mathcal T\).

We aim to exclude such pairs for \(x\notin\overline V_0\).
For this, put \(\widetilde P=\psi\circ P\), where \(\psi\) is a Hamiltonian diffeomorphism
supported outside \(P(\overline V_0)\). Then \(\widetilde P=P\) on \(\overline V_0\).
For each open product cell \(S\) of \(\mathcal T\times\Delta_a\), consider
the family
\[
 F_{\psi,S}\colon
 \{(z,u,v)\in S:\phi_G^u z\notin\overline V_0\}\longrightarrow X\times X,
 \qquad
 (z,u,v)\longmapsto\bigl(\psi(P(\phi_G^u z)),\phi_G^v z\bigr).
\]
A Hamiltonian perturbation near \(P(\phi_G^u z)\) varies the first coordinate
freely while fixing the second. Parametric transversality therefore gives a
single \(\psi\), arbitrarily close to the identity, for which every \(F_{\psi,S}\)
is transverse to the diagonal. Each domain has dimension at most \(3\), so its
image misses the diagonal, whose codimension is \(2d>3\). Together with the conclusion on
\(\overline V_0\), this gives \((x,\widetilde P(x))\notin\mathcal R\)
for all \(x\notin V_0\).

Choose the perturbation \(\psi\) above with displacement less than
\(\min_{x\notin V_0}\operatorname{dist}(x,P(x))\), so that \(\Fix(\widetilde P)=\mathcal V\).
Writing \(P\) for \(\widetilde P\), we may now also assume that the graph of
\(P\) over \(X\setminus V_0\) is disjoint from \(\mathcal R\).
Compactness gives \(m>0\) such that
\begin{equation}\label{forest-graph-separation}
 \operatorname{dist}\bigl((x,P(x)),\mathcal R\bigr)\ge m
 \qquad\text{for every }x\notin V_0.
\end{equation}

\smallskip\noindent\emph{Constructing the cutoff.}
Choose tubes \(U_{\mathrm{in}}\Subset U\Subset V_0\) about \(\mathcal T\),
with \(U\) of radius \(\xi\), and a smooth function \(\rho\) equal to \(-3\) on
\(U_{\mathrm{in}}\) and \(3\) off \(U\).
Choose a smooth nondecreasing \(\chi\) equal to \(0\) on \((-\infty,-1]\)
and \(1\) on \([1,\infty)\). Fix a smooth \(\eta\colon\mathbb R\to[-1,1]\)
with \(0\le\eta'\le1\) and \(\eta(y)=y\) for \(|y|\le\tfrac12\).
For \(0<b\le a\) and \(\sigma>0\), set \(w(y)=\sigma\eta(y/\sigma)\) and define
\[
 \begin{aligned}
 c(z,t)&=\tfrac12\bigl(\chi(z+t/\sigma)+\chi(z-t/\sigma)\bigr),\\
 k(y,z)&=ay-(a-b)\int_0^{w(y)}(1-c(z,t))\,dt.
 \end{aligned}
\]
Then \(b\le\partial_y k\le a\) and \(|\partial_z k|\le\sigma\,\partial_y k\),
and \(K_b=k(G,\rho)\) equals \(bG\) near \(\mathcal T\) and \(aG\) off \(U\).
Indeed, \(|w(y)|\le\sigma\), so \(c(-3,t)=0\) and \(c(3,t)=1\) throughout
the integration interval. Since \(w(y)=y\) for \(|y|\le\sigma/2\), the inner equality
holds on \(U_{\mathrm{in}}\cap\{|G|<\sigma/2\}\), a neighborhood of
\(\mathcal T\) independent of \(b\) because \(G|_{\mathcal T}=0\).
Differentiating in \(y\) and using \(0\le w'\le1\) gives
\(b+(a-b)c(z,w(y))\le\partial_y k\le a\). In the \(z\)-direction,
\[
 \partial_z k=\tfrac{\sigma(a-b)}2
 \bigl(\chi(z+w(y)/\sigma)-\chi(z-w(y)/\sigma)\bigr).
\]
It follows that
\(|\partial_z k|\le\sigma(a-b)c(z,w(y))\le\sigma\,\partial_y k\).
For \(v\in T_xX\), the chain rule gives, with the derivatives of \(k\)
evaluated at \((G(x),\rho(x))\),
\begin{align*}
	\omega_x(X_{K_b}(x),v)
	&= dK_b(x)[v]  = (\partial_y k)\,dG(x)[v]
	+(\partial_z k)\,d\rho(x)[v] \\
	&= (\partial_y k)\,\omega_x(X_G(x),v)
	+(\partial_z k)\,\omega_x(X_\rho(x),v).
\end{align*}
By nondegeneracy of \(\omega\),
\[
 X_{K_b}=(\partial_y k)(G,\rho)\,X_G+(\partial_z k)(G,\rho)\,X_\rho.
\]
Since \(\partial_y k\ge b>0\), define
\[Y_b:=X_G+\frac{(\partial_z k)(G,\rho)}{(\partial_y k)(G,\rho)}X_\rho.\]
Since \(X_{K_b}=(\partial_y k)(G,\rho)\,Y_b\) and \(0<b\le(\partial_y k)(G,\rho)\le a\),
every time-one \(K_b\)-trajectory is a reparametrized \(Y_b\)-trajectory
of duration \(T\in[b,a]\).
Since \(|\partial_z k|\le\sigma\,\partial_y k\), the coefficient of \(X_\rho\)
in \(Y_b\) has absolute value at most \(\sigma\), so
\(|Y_b(x)-X_G(x)|\le\sigma|X_\rho(x)|\) for every \(x\in X\).

\medskip\noindent\makebox[\linewidth][c]{%
\begin{minipage}{.92\linewidth}
\centering
\includegraphics[width=\linewidth]{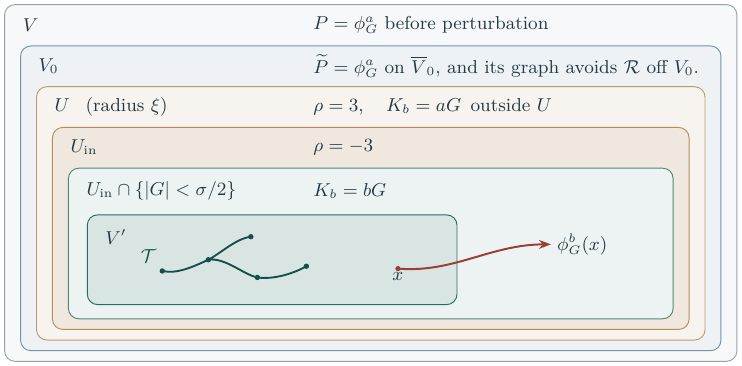}\par
\medskip
\small\emph{Neighborhoods used in Step~3.}\par
\end{minipage}}\par

\medskip\noindent\emph{Fixed points of \(P_b\).}
Set
\begin{equation}\label{forest-shortened-map}
 P_b=\phi_{K_b}^1\circ\phi_G^{-a}\circ P.
\end{equation}
On \(V_0\), we have \(P=\phi_G^a\) and \(P_b=\phi_{K_b}^1\).
Every zero of \(X_G\) in \(V_0\) is a vertex, since \(X_G(x)=0\) implies \(P(x)=\phi_G^a(x)=x\). The compact set \(\operatorname{supp}d\rho\) lies in \(V_0\) and misses the vertices because \(\rho\) is constant near \(\mathcal T\). Hence \(X_G\) is nonzero on \(\operatorname{supp}d\rho \subset \overline U\setminus U_{\mathrm{in}}\subset V_0\setminus\mathcal V\).
For any fixed \(\xi\) and
sufficiently small \(\sigma\), this gives \(|Y_b-X_G|\le |X_G|/8\) everywhere.
At a fixed point \(x\in V_0\), the \(Y_b\)-trajectory returns to \(x\) in time
\(T\in[b,a]\), so \eqref{forest-short-time} forces \(X_G(x)=0\).
Conversely, \(K_b=bG\) near every vertex.
Hence, \(\Fix(P_b)\cap V_0=\mathcal V=\Fix(P)\).

Suppose now that \(P_b(x)=x\) with \(x\notin V_0\). Since \(K_b=aG\)
off \(\overline U\), a $K_b$-trajectory from \(\phi_G^{-a}P(x)\) that avoided
\(\overline U\) would end at \(\phi_G^a(\phi_G^{-a}P(x))=P(x)\).
But \(x\notin V_0\) and \(\Fix(P)\subset V_0\), so \(P(x)\ne x\).
Hence the trajectory ending at \(x\) must meet \(\overline U\).
Parametrize this trajectory by \(Y_b\)-time as \(\gamma:[0,T]\to X\).
Its endpoints are \(\gamma(0)=\phi_G^{-a}(P(x))\) and \(\gamma(T)=P_b(x)=x\).
Choose \(s\in[0,T]\) with \(\gamma(s)\in\overline U\) and \(z\in\mathcal T\)
with \(|\gamma(s)-z|\le\xi\). Set \(h(t)=|\gamma(t)-\phi_G^{t-s}z|\).
Since \(h(s)\le\xi\), Grönwall’s inequality on each side of \(s\) gives
\[
h(t)\le e^{L|t-s|}\bigl(\xi+a\sigma\|X_\rho\|_\infty\bigr).
\]
Since \((T-s,a-s)\in\Delta_a\), the pair
\((\phi_G^{T-s}z,\phi_G^{a-s}z)\) lies in \(\mathcal R\).
Then, we obtain
\begin{align*}
	\operatorname{dist}\bigl((x,P(x)),\mathcal R\bigr)
	&\le |x-\phi_G^{T-s}z| + |P(x)-\phi_G^{a-s}z| \\
	&= h(T) + \bigl|\phi_G^a(\gamma(0))-\phi_G^a(\phi_G^{-s}z)\bigr| \\
	&\le h(T) + \operatorname{Lip}(\phi_G^a)\,h(0) \\
	&\le C\bigl(\xi+a\sigma\|X_\rho\|_\infty\bigr),
\end{align*}
where \(C=e^{La}\bigl(1+\operatorname{Lip}(\phi_G^a)\bigr)\). Here \(\operatorname{Lip}(\phi_G^a)\) denotes the Lipschitz constant of the time-\(a\) map \(\phi_G^a\) with respect to the distance in the chosen Euclidean embedding.

Fix \(\xi>0\) with \(C\xi<m\). Once \(\rho\) is chosen, take \(\sigma>0\)
small enough that \(|Y_b-X_G|\le |X_G|/8\) and \(C(\xi+a\sigma\|X_\rho\|_\infty)<m\).
By \eqref{forest-graph-separation}, the latter bound excludes every fixed point
outside \(V_0\). Hence \(\Fix(P_b)=\Fix(P_b)\cap V_0=\mathcal V\).

Take a neighborhood \(V'\) of \(\mathcal T\) compactly contained in
\(W=U_{\mathrm{in}}\cap\{|G|<\sigma/2\}\), where \(K_b=bG\).
Let \(d_0>0\) be the distance from \(\overline{V'}\) to \(X\setminus W\).
A \(G\)-trajectory travels at most \(t\|X_G\|_\infty\) in time \(t\).
Choose \(0<b_0\le a\) with \(b_0\|X_G\|_\infty<d_0\).
Then every \(G\)-trajectory starting in \(V'\) stays in \(W\) throughout
\([0,b_0]\). Since \(K_b=bG\) on \(W\) and \eqref{forest-shortened-map}
gives \(P_b=\phi_{K_b}^1\) on \(V_0\), we have
\(P_b(x)=\phi_{K_b}^1(x)=\phi_G^b(x)\) for every \(x\in V'\) and every \(0<b\le b_0\).

\medskip
\Needspace{4\baselineskip}
\noindent\textbf{Step~4. Collapse each tree to its root.}\par\nobreak\noindent
Fix a tree \(T\subset\mathcal T\). We construct a ball \(D_T\Subset V'\)
around \(T\) and a vector field \(R\) satisfying \(dG(R)=G\) and pointing
outward along \(\partial D_T\).

By Proposition~\ref{discs}\ref{discs-vertices}, each vertex \(v\) admits a
Darboux chart \(U_v\) in which \(G\) is a quadratic form. Shrink these
charts to be disjoint and choose a closed coordinate ball \(B_v\Subset U_v\)
centered at each vertex.
In the vertex coordinates \(x=(x_1,\ldots,x_{2d})\), set
\[
 R_v=\tfrac12\sum_{i=1}^{2d}x_i\partial_{x_i}.
\]
Since \(G\) is quadratic on \(U_v\), we have \(R_v(G)=G\). Moreover,
\(R_v(|x|^2)=|x|^2>0\) on \(\partial B_v\).
For each edge \(C_e:[0,1]\to X\) from \(v\) to \(w\), choose a closed
interval \(I_e=[a_e,b_e]\subset(0,1)\) with
\(C_e(a_e)\in\operatorname{int}B_v\) and \(C_e(b_e)\in\operatorname{int}B_w\).
Choose disjoint tubular neighborhoods \(V_e\) of the segments \(C_e(I_e)\).
Choose a metric near $\mathcal T$ that is Euclidean near the vertex balls.
Along \(C_e(I_e)\), complete \(\nabla G/|\nabla G|\) to an orthonormal
frame of the normal bundle. In the chosen
frame, write a normal vector at \(C_e(s)\) as \((y,z)\), where \(y\) is its
component along \(\nabla G/|\nabla G|\) and \(z=(z_1,\ldots,z_{2d-2})\)
collects its remaining components.
The normal exponential map then gives tube coordinates \((s,y,z)\).
Since \(\partial_yG=|\nabla G|>0\) along the edge,
shrinking \(V_e\) allows us to replace \(y\) by \(t=G\).
Thus \((s,t,z)\) are also tube coordinates.

Set \(F_e=t^2+|z|^2\) and choose \(\varepsilon_e>0\) so that
the closed tube \(\{(s,t,z):s\in I_e,\ F_e\leq\varepsilon_e^2\}\)
lies in \(V_e\). On \(V_e\), define
\[
 R_e=t\partial_t+\tfrac12\sum_j z_j\partial_{z_j}.
\]
Since \(t=G\), we have \(R_e(G)=G\). Along \(F_e=\varepsilon_e^2\),
\(R_e(F_e)=2t^2+|z|^2>0\), so \(R_e\) points outward.
By Proposition~\ref{discs}\ref{discs-vertices}, the edge is
radial on each endpoint overlap. Since \(G\) is quadratic, its unit gradient is constant along the ray. Choosing the normal frame constant there makes the \(z_j\) linear in the vertex coordinates. Thus \(R_v(z_j)=z_j/2\), and together with \(R_v(t)=t\) this gives \(R_v(F_e)=R_e(F_e)\) on the overlap.

Take a partition of unity \(\{\chi_v,\chi_e\}\) subordinate to the vertex
charts and edge tubes. Since \(B_v\Subset U_v\), we may arrange that
\(\chi_v=1\) near the exposed part of \(\partial B_v\), including its
corners with the surfaces \(F_e=\varepsilon_e^2\). Set
\[
 R=\sum_v\chi_v R_v+\sum_e\chi_e R_e.
\]
Then, $R(G)=G$. Along \(F_e=\varepsilon_e^2\), the partition weights sum
to one, so \(R(F_e)=2t^2+|z|^2>0\). Near each corner, \(R=R_v\) points
outward across both the vertex sphere and the surface \(F_e=\varepsilon_e^2\).
Hence \(R\) remains outward after a monotone rounding.

Rounding the union of the vertex balls and edge tubes of \(T\) gives a
closed ball \(D_T\Subset V'\). Since \(R\) points outward along
\(\partial D_T\), its time-\(2\log r\) flow parametrizes an inner collar
by \((r,\theta)\in(r_0,1]\times\partial D_T\) for some \(0<r_0<1\),
with \(r=1\) on the boundary. Set \(q=G|_{\partial D_T}\). Integrating \(R(G)=G\)
along the flow gives \(G(r,\theta)=r^2q(\theta)\) for $r\ge r_0$.

Choose smooth polar coordinates \((r,\theta)\) on \(D_T\) centered at \(o_T\) and agreeing with the collar coordinates for \(r_0<r\leq1\).
Following Takens~\cite{Takens}, choose a smooth function
\(h:[0,1]\to\R\) vanishing to infinite order at \(0\), with
\(h(r),h'(r)>0\) for \(0<r\leq1\) and \(h(r)=r^2\) for \(r_0\leq r\leq1\).
Set \(G_0=G\) on \(X\setminus\bigcup_T D_T\). On each ball \(D_T\), set
\(G_0(r,\theta)=h(r)q(\theta)\) for \(r>0\) and \(G_0(o_T)=0\).
Thus \(G_0\) is smooth and \(dG_0(o_T)=0\) for every tree \(T\).

A critical point of \(G_0\) with \(r>0\) would require both
\(q(\theta)=0\) and \(dq_\theta=0\), since \(h,h'>0\).
Now evaluate the original function \(G\) at the boundary point \((1,\theta)\) with this same \(\theta\). The collar formula \(G=r^2q(\theta)\) gives
$dG_{(1,\theta)}=2q(\theta)\,dr+dq_\theta=0$.
This would put \((1,\theta)\) in \(\operatorname{Crit}(G)\cap\partial D_T\), which is empty. Hence \(G_0\) has no critical point in \(D_T\setminus\{o_T\}\). Since \(dG_0(o_T)=0\) and \(G_0=G\) outside the balls, it follows that
\[
\operatorname{Crit}(G_0)\cap V'=\{o_T:T\text{ is a tree of }\mathcal T\}.
\]

Let \(D=\bigcup_T D_T\). Since \(D\Subset V'\), choose \(b>0\) small enough that \(\phi_G^t(D)\subset V'\) for \(0\leq t\leq b\) and, by Step 3, \(P_b=\phi_G^b\) on \(V'\). To replace the \(G\)-flow there by the \(G_0\)-flow, set \(\Psi_b=\phi_{G_0}^b\circ\phi_G^{-b}\). Then \(x\in V'\) is fixed by \(\Psi_b\circ P_b\) precisely when \(\phi_{G_0}^b(x)=x\). For sufficiently small \(b\), Lemma 2.1 applied to \(X_{G_0}\) with \(\varepsilon=0\) implies that any such trajectory is constant. Thus the fixed points in \(V'\) are the critical points of \(G_0\) there, namely the roots.

Now let \(x\notin V'\). For \(0\leq t\leq b\), we have \(\phi_G^{-t}(x)\notin D\),
since \(\phi_G^t(D)\subset V'\). Along this trajectory \(X_{G_0}=X_G\), so
\(\phi_{G_0}^b(\phi_G^{-b}(x))=x\). Thus \(\Psi_b(x)=x\).
If \((\Psi_b\circ P_b)(x)=x\), then \(P_b(x)=\Psi_b^{-1}(x)=x\),
contradicting \(\Fix(P_b)=\mathcal V\subset V'\) from Step~3.
Hence the roots are precisely the fixed points of \(\Psi_b\circ P_b\) on \(X\).
\end{proof}

\section{Proof of the uniform small-period criterion}\label{sec:small-period}

\subsection{Admissible partitions}\label{subsec:constructing-fixed-points}

Let \((X^{2d},\omega_0)\) be a closed, connected symplectic manifold with
\(d\ge3\). Fix a Morse function \(f:X\to\R\) and write \(\mathcal V=\Crit(f)\).
We seek a \textit{partition} of \(\mathcal V\) in which each part is the vertex set
of a tree. For \(H^0=\lambda f\) with \(\lambda>0\) sufficiently small,
the constant-cap grading at \(v\in\mathcal V\) is
\(\mu_v=\operatorname{ind}_f(v)-d\). Thus an integer shift \(j_v\) in
Proposition~\ref{discs} prescribes the Morse index
\(i_v=\operatorname{ind}_f(v)-2j_v\) for the auxiliary function \(G\) at \(v\).

Call a partition \(\mathcal V=P_1\sqcup\cdots\sqcup P_r\) \emph{admissible}
if the shifts can be chosen so that
\begin{itemize}
	\itemsep 0pt
  \item \(1\le \operatorname{ind}_f(v)-2j_v\le 2d-2\) for every vertex \(v\), and
  \item \(j_v-j_w\in c_1(\pi_2(X))\) whenever \(v,w\) lie in the same part.
\end{itemize}

\begin{prop}\label{admissible-partitions}
The smallest integer \(r\) for which \(\mathcal V\) admits an admissible partition into \(r\) parts is one if \(N_X<d\) and two if \(N_X\ge d\), including \(N_X=\infty\).
\end{prop}

\begin{proof}
Write \(k_v=\operatorname{ind}_f(v)\) for the Morse index at \(v\) and
\(i_v=k_v-2j_v\) for the shifted index.
First, two parts always suffice. Partition the vertices according to whether their
Morse index is below \(d\) or at least \(d\), and set \(j_v=-1\) on the
first part and \(j_v=1\) on the second. Then \(i_v\)
lies in \([2,d+1]\) on the first part and in \([d-2,2d-2]\) on the second.
Since \(d\ge3\), both intervals lie in \([1,2d-2]\). The second admissibility condition holds because \(j_v-j_w=0\in c_1(\pi_2(X))\) whenever \(v\) and \(w\) lie in the same part.

If \(N_X<d\), one part suffices. Choose
\[
  j_v=
  \begin{cases}
    -N_X, & k_v=0,\\
    0,    & 1\le k_v\le 2d-2,\\
    N_X,  & k_v\in\{2d-1,2d\}.
  \end{cases}
\]
For the three exceptional Morse indices \(0,2d-1,2d\), the shifted indices
are \(2N_X\), \(2d-1-2N_X\), and \(2d-2N_X\), respectively. All three
lie in \([1,2d-2]\) because \(1\le N_X\le d-1\). Every shift is a multiple
of \(N_X\), so \(j_v-j_w\in N_X\Z=c_1(\pi_2(X))\) for every pair \(v,w\).

If \(N_X\ge d\), one part cannot suffice. For each \(0\le s\le d-1\),
the class \([\omega_0]^s\) is nonzero.
Since \(\mathcal V=\operatorname{Crit}(f)\), the weak Morse inequality in degree \(2s\)~\cite[Theorem~5.2, p.~29]{Milnor} gives
\[
  \#\{v\in\mathcal V:k_v=2s\}\ \ge\ \dim H^{2s}(X;\R)\ \ge\ 1.
\]
Choose one vertex for each of the \(d\) distinct Morse indices \(0,2,\ldots,2d-2\).
Since \(i_v=k_v-2j_v\) are also even, the admissibility bound \(1\le i_v\le 2d-2\) leaves only \(d-1\) possible
values, namely \(2,4,\ldots,2d-2\). Thus two chosen vertices \(v,w\) have
the same shifted index, that is, \(k_v-2j_v=k_w-2j_w\).
May assume \(k_v>k_w\). Then,
$j_v-j_w=(k_v-k_w)/2\in\{1,\ldots,d-1\}$.
The difference \(j_v-j_w\) is too small to be a positive multiple of \(N_X\) when \(N_X\) is finite. When \(N_X=\infty\), the only spherical Chern number is zero. Thus \(j_v-j_w\notin c_1(\pi_2(X))\), so admissibility forces \(v\) and \(w\) to lie in different parts.
\end{proof}

\subsection{The obstruction to a single fixed point}

Let \((X^{2d},\omega)\) be closed and connected, with \(N_X\ge d\ge2\).
Then \(X\) is weakly monotone.\footnote{Weak monotonicity means that no
sphere class \(A\in\pi_2(X)\) with \(\omega(A)>0\) has
\(3-d\le c_1(TX)(A)<0\).}
Fix a one-periodic Hamiltonian \(H\) with time-one map \(\phi\). We use
coefficients in \(\mathbb F_2\) and the grading in which a critical point
of Morse index \(j\) for a small Morse Hamiltonian has Floer degree \(j-d\).

\smallskip
\noindent\textbf{Global Floer homology.}
Suppose first that \(H\) is nondegenerate. A capped contractible one-periodic
orbit \(\bar y=(y,v)\), where \(v\) is a disc spanning \(y\), has action
\(\mathcal A_H(\bar y)=\int_0^1 H_t(y(t))\,dt+\int_{D^2}v^*\omega\).
The Floer degree of \(\bar y\) is its Conley--Zehnder index
\(\CZ(\bar y)\in\Z\), computed using a symplectic trivialization of
\(v^*TX\) over the capping disc.
The Floer chain complex \(CF_*(H)\) consists of formal sums
\(\xi=\sum_{\bar y}a_{\bar y}\bar y\), with \(a_{\bar y}\in\mathbb F_2\),
satisfying the Novikov finiteness condition: for each \(C\in\R\), only
finitely many terms with nonzero coefficient have action at least \(C\).
For a regular choice of compatible almost complex structures \(J_t\), let
\(\mathcal M_1(y,z)\) denote the space of parametrized Floer cylinders
of Fredholm index one from \(y\) to \(z\). The differential is
\[
  \partial(y,v)=\sum_z\ \sum_{[u]\in\mathcal M_1(y,z)/\R}(z,v\#u)
    =\sum_{\bar z}n(\bar y,\bar z)\,\bar z .
\]
Here \(n(\bar y,\bar z)\) counts, modulo two, the rigid Floer cylinders
\(u\colon\R\times S^1\to X\) from \(y\) to \(z\) compatible with the
cappings. We identify cylinders that differ by translation in the
\(\R\)-coordinate. Two cappings of \(z\) are identified when
the sphere obtained by gluing one to the reverse of the other has zero
symplectic area and zero first Chern number. We write \(HF_*(H)\) for the homology
of this complex.

For degenerate \(H\), choose a nondegenerate perturbation \(H_0\) and
define \(HF_*(H)=HF_*(H_0)\). To see that this is well defined, let
\(H_1\) be another such perturbation. A homotopy from \(H_0\) to \(H_1\)
induces a continuation map \(\Phi_{01}\colon HF_*(H_0)\to HF_*(H_1)\).
On homology, continuation maps depend only on the endpoints, compose under
concatenation, and give the identity for a constant homotopy
\cite[Theorem~5.2]{HS}. Thus the map \(\Phi_{10}\) induced by the reversed
homotopy satisfies \(\Phi_{10}\Phi_{01}=\mathrm{id}\) and
\(\Phi_{01}\Phi_{10}=\mathrm{id}\). Hence the two perturbations give
canonically isomorphic homology groups.

Recapping shifts the degree by twice a spherical
Chern number, so the degree of the underlying nondegenerate orbit \(y\)
is well defined in
\[
  \Gamma_X=
  \begin{cases}
    \Z/(2N_X\Z), & N_X<\infty,\\
    \Z, & N_X=\infty.
  \end{cases}
\]
We write \([k]\) for the image of \(k\in\Z\) in \(\Gamma_X\).

\smallskip
\noindent\textbf{Local Floer homology.}
Let \(x\) be an isolated contractible one-periodic orbit of \(H\), and fix
a capping \(\bar x=(x,v)\). Choose a tubular neighborhood \(U\) of the
graph of \(x\) in \(S^1\times X\) whose closure contains no other complete
one-periodic orbit of \(H\). Choose a sufficiently \(C^2\)-small
perturbation \(K\) of \(H\), with \(K-H\) supported in \(U\), such that
the one-periodic orbits \(y_1,\ldots,y_m\) of \(K\) in \(U\) are
nondegenerate. Each \(y_i\) inherits a canonical capping class from \(v\).
Indeed, gluing to \(v\) any annulus joining \(x\) to \(y_i\) within the
disc fibers \(U_t\) gives the same capping class. Write \(\bar y_i\) for
this capped orbit.

The local chain group in degree \(k\) is
\[
  CF^{\mathrm{loc}}_k(K,U;\bar x)
    =\bigoplus_{\CZ(\bar y_i)=k}\mathbb F_2\,\bar y_i .
\]
For generators \(\bar y_i,\bar y_j\) of degrees \(k,k-1\), respectively,
let \(n_U(\bar y_i,\bar y_j)\) count, modulo two and up to translation,
the rigid Floer cylinders between them for regular data \((K,J_t)\) such that
\[
  u(s,t)\in U_t\qquad\text{for every }(s,t)\in\R\times S^1 .
\]
The local differential is \(\partial_U\bar y_i=\sum_j n_U(\bar y_i,\bar y_j)\bar y_j\).
For sufficiently small \(U\) and \(K-H\), the local Floer construction
gives \(\partial_U^2=0\) \cite[\S3.2]{GGlocal}.
Local continuation identifies the resulting homology groups for different
choices of \(U\), \(K\), and \(J_t\). We denote this homology by
\(HF^{\mathrm{loc}}_*(H,\bar x)\).

Define the local support of \(\bar x\) by
\(S(\bar x)=\{k\in\Z\mid HF^{\mathrm{loc}}_k(H,\bar x)\ne0\}\).
Its image \(S(x)\) in \(\Gamma_X\) is independent of the capping by the
recapping formula above.

\begin{lemma}\label{lem:floer-support}
Let \(H\) be a one-periodic Hamiltonian on a closed, connected symplectic
manifold \((X^{2d},\omega)\) with \(N_X\ge d\ge2\), and let \(\phi\)
be its time-one map.
\begin{enumerate}[label=\textup{(\arabic*)},ref=\textup{(\arabic*)},leftmargin=14pt]
\item\label{obstruction-global}
If \(H_j(X;\mathbb F_2)\ne0\), then \(HF_{[j-d]}(H)\ne0\).
In particular, \(HF_{[2r-d]}(H)\ne0\) for \(0\le r\le d\).

\item\label{obstruction-detection}
Suppose \(\Fix(\phi)\) is finite. For every \(\alpha\in\Gamma_X\) with
\(HF_\alpha(H)\ne0\), there is a contractible one-periodic orbit \(x\)
with \(\alpha\in S(x)\), even when the spherical periods are nondiscrete.

\item\label{obstruction-support}
Let \(x\) be an isolated contractible one-periodic orbit, fix a capping
\(\bar x\), and put \(\nu=\dim\ker(D\phi_{x(0)}-I)\). There is an integer
\(a\) such that \(S(\bar x)\subset\{a,\ldots,a+\nu\}\). If either endpoint
belongs to \(S(\bar x)\), it is the only degree in \(S(\bar x)\).
When \(\nu=2d\), one can take \(a\equiv d\pmod 2\).
\end{enumerate}
\end{lemma}

\begin{proof}
Let \(\Lambda\) denote the Novikov ring. By \cite[Theorem~6.1]{HS},
there is an isomorphism of graded \(\Lambda\)-modules
\(HF_*(H)\cong H_{*+d}(X;\mathbb F_2)\otimes_{\mathbb F_2}\Lambda\).
For any nonzero \(c\in H_j(X;\mathbb F_2)\), the class \(c\otimes 1\)
gives \(HF_{[j-d]}(H)\ne0\).
Since \([\omega]^r\ne0\) for \(0\le r\le d\), each
\(b_{2r}(X)\) is positive. Hence \(H_{2r}(X;\mathbb F_2)\ne0\),
and taking \(j=2r\) proves \ref{obstruction-global}.

For \ref{obstruction-detection}, finiteness of \(\Fix(\phi)\) ensures that
the one-periodic orbits are isolated. Ginzburg and G\"urel
\cite[\S3.1.2, p.~310]{GGconley} observe that if every capped orbit has
zero local Floer homology in degree \(k\), then \(HF_k(H)=0\), even
without rationality. Thus \(HF_\alpha(H)\ne0\) forces
\(HF^{\mathrm{loc}}_k(H,\bar x)\ne0\) for some capped orbit \(\bar x\)
and some \(k\) with \([k]=\alpha\). By definition, \(\alpha\in S(x)\).

For \ref{obstruction-support}, local Floer homology is, up to shift, the
local Morse homology of a generating function whose Hessian has kernel
isomorphic to \(\ker(D\phi_{x(0)}-I)\) \cite[proof of Theorem~1.9]{CGiterated}.
If \(m\) is the Morse index, the Morse homology is supported in
\([m,m+\nu]\). Nonvanishing at its
upper endpoint forces concentration there \cite[\S2.4, Proposition~2.6(i)]{Mazzucchelli},
and local Morse duality gives the lower endpoint assertion.
When \(\nu=2d\), the return derivative is the identity and the lower
endpoint is \(-d\) up to an even Maslov shift \cite[\S4.3]{GGlocal}.
\end{proof}

\begin{prop}\label{obstruction}
Let \((X^{2d},\omega)\) be a closed, connected symplectic manifold with \(d\ge2\).
If \(N_X\ge d\), including \(N_X=\infty\), every Hamiltonian
diffeomorphism of \(X\) has at least two fixed points. When \(d=2\)
and \(N_X>2\), every such diffeomorphism has at least three fixed points.
\end{prop}

\begin{proof}
Assume that \(\Fix(\phi)\) is finite. By Lemma~\ref{lem:floer-support}\ref{obstruction-global}, the
classes \([-d],[-d+2],\ldots,[d]\) all have nonzero Floer homology.
When \(N_X=d\), only the first and last coincide, giving \(d\) distinct
classes. When \(N_X>d\), all \(d+1\) are distinct. Each has parity \(d\).

We claim that \(S(x)\) contains at most \(d-1\) classes of this parity.
By Lemma~\ref{lem:floer-support}\ref{obstruction-support}, if \(S(\bar x)\) contains an endpoint of
\(\{a,\ldots,a+\nu\}\), it contains just one degree. Otherwise only the interior degrees
\(a+1,\ldots,a+\nu-1\) can occur. If \(\nu<2d\), these are at most
\(2d-2\) consecutive integers, so at most \(d-1\) have parity \(d\).
If \(\nu=2d\), then \(a\equiv d\pmod 2\), and the interior degrees of
parity \(d\) are \(a+2,a+4,\ldots,a+2d-2\), again \(d-1\) in number.
Passing to \(\Gamma_X\) can only decrease the count.

By part (2) of the lemma, each of the degree classes \([-d],[-d+2],\ldots,[d]\)
belongs to \(S(x)\) for some contractible one-periodic orbit \(x\).
There are at least \(d\) of them, so at least two fixed points
are required. If \(d=2\) and \(N_X>2\), the three classes \([-2],[0],[2]\)
are distinct and each orbit contributes to at most one. Hence there are
at least three fixed points.
\end{proof}

\begin{remark}
For negatively monotone \(X^{2d}\) with \(d\ge2\) and \(N_X\ge d\),
the cup-length estimate of L\^e and Ono~\cite{LeOno} gives at least three
fixed points for every Hamiltonian diffeomorphism. When both \(c_1(TX)\)
and \([\omega]\) vanish on \(\pi_2(X)\), Rudyak and Oprea~\cite{RudyakOprea}
give at least \(2d+1\) fixed points. For standard \(\mathbb{CP}^2\), where
\(N_X=3\), the three-point bound in Proposition~\ref{obstruction} is
precisely Fortune's bound~\cite{Fortune}.
\end{remark}

\subsection{Completion of the proof}
\begin{proof}[Proof of Theorem~\ref{thm:uniform-small-period}]
Fix a Morse function \(f\) on \(X\) and set \(H^0=\lambda f\) for
\(\lambda>0\) sufficiently small. Choose the convex neighborhood
\(\mathcal U\) of \(\omega_0\) and the constant \(\eta>0\) as in
Proposition~\ref{actions}. Fix \(\omega\in\mathcal U\) and \(Q\in\pi_2(X)\)
with \(c_1(Q)=0\) and \(0<\delta:=\omega(Q)<\eta\).
By Proposition~\ref{admissible-partitions}, \(\mathcal V=\Crit(f)\) admits
an admissible partition into \(r\) parts, where \(r=1\) if \(N_X<d\) and
\(r=2\) if \(N_X\ge d\). Fix such a partition with shifts \(j_v\).
In each part \(P_i\), choose a root \(o_i\) and join it to every other
vertex \(v\in P_i\) by an edge oriented from \(o_i\) to \(v\).
Admissibility gives \(j_v-j_{o_i}\in c_1(\pi_2(X))\). Choose
\(B_v\in\pi_2(X)\) with \(c_1(B_v)=j_v-j_{o_i}\), and take \(B_{o_i}=0\).

Apply Proposition~\ref{actions} to the partition
\(\mathcal V=\bigsqcup_{v\in\mathcal V}\{v\}\), prescribing \(\omega(B_v)\)
on each part \(\{v\}\). For the resulting Hamiltonian \(H\), write
\(a_v:=a_v(H)\) for the constant-cap action at \(v\). Then
\(a_v=\omega(B_v)+m_v\delta\) for some \(m_v\in\Z\).
Each vertex $v$ remains stationary and nondegenerate and retains its grading
\(\mu_v\). For each edge
\(e:o_i\to v\), set \(A_e=-B_v+(m_{o_i}-m_v)Q\). Since \(\omega(Q)=\delta\)
and \(c_1(Q)=0\), we have \(\omega(A_e)=a_{o_i}-a_v\) and
\(c_1(A_e)=j_{o_i}-j_v\). This verifies Proposition~\ref{discs}\ref{discs-periods}.
The bound \(1\le i_v\le 2d-2\) in Proposition~\ref{discs}\ref{discs-indices}
holds by admissibility. Proposition~\ref{forest-merger} therefore gives a
Hamiltonian diffeomorphism of \((X,\omega)\) whose fixed points are
precisely the \(r\) roots.

If \(N_X\ge d\), Proposition~\ref{obstruction} gives the matching lower
bound of two fixed points. If \(N_X<d\), the minimum is one, since a
fixed-point-free Hamiltonian diffeomorphism would be vacuously nondegenerate
and would violate the known Arnold bound~\cite[Theorem~1.1]{FO}.

It remains to obtain two fixed points when \(N_X<d\). In this case the
forest is a single tree. It has at least one edge, since \(f\) has distinct
minimum and maximum points. Deleting one edge gives two trees, and the
same shifts and remaining edge classes still satisfy
Proposition~\ref{discs}\ref{discs-periods}--\ref{discs-indices}.
Choosing one root in each tree and applying Proposition~\ref{forest-merger}
gives a Hamiltonian diffeomorphism with exactly two fixed points.
\end{proof}

\section{Applications}

\subsection{Symplectic products}

\begin{cor}[Products of two symplectic manifolds]\label{cor:products}
Let \((M,\omega_M)\) and \((N,\omega_N)\) be closed connected symplectic
manifolds with sphere classes \(B\in\pi_2(M)\) and \(C\in\pi_2(N)\)
of positive area and positive Chern number. Write \(u=c_1(TM)(B)\),
\(v=c_1(TN)(C)\), and put
\[
 X=M\times N,\qquad \omega_A=\omega_M\oplus A\omega_N,\qquad
 A_*=\frac{v\,\omega_M(B)}{u\,\omega_N(C)}.
\]
If \(\dim X=2d\ge6\), then for every \(A\ne A_*\) sufficiently close to
\(A_*\), \((X,\omega_A)\) admits a Hamiltonian diffeomorphism with exactly
two fixed points. For each such \(A\), it admits one with exactly one
fixed point if and only if \(N_X<d\).

If \(\dim X=4\), the factors are spheres and the equal-area product admits
a Hamiltonian diffeomorphism with exactly two fixed points.
\end{cor}
\begin{proof}
By the product splitting, \(Q=(vB,-uC)\) has Chern number \(vu-uv=0\)
and area \(\omega_A(Q)=u\,\omega_N(C)(A_*-A)\).
If \(2d\ge6\), apply Theorem~\ref{thm:uniform-small-period} at
\(\omega_{A_*}\). For every sufficiently close \(A\ne A_*\),
\(\omega_A\) lies in the prescribed neighborhood and one of \(\pm Q\)
has area in \((0,\eta)\). Both conclusions follow.
In dimension four each factor is a closed oriented surface with nonzero
\(\pi_2\), hence a sphere. Taking \(A=(\int_M\omega_M)/(\int_N\omega_N)\)
gives equal areas, so \cite{JiaoS2S2} applies.
\end{proof}

\begin{cor}[Sphere products]\label{main}
Let \((M^{2n},\omega)\) be closed and connected with \(n\ge 2\), and let
\(\sigma\) be an area form of total area one on \(S^2\).
Suppose \(B\in\pi_2(M)\) satisfies \(\omega(B)c_1(B)>0\), and set
\(A_*=2\omega(B)/c_1(B)\). For every \(A\ne A_*\) sufficiently close to
\(A_*\), the product \((M\times S^2,\omega\oplus A\sigma)\) admits a
Hamiltonian diffeomorphism with exactly one fixed point and another with
exactly two fixed points.
\end{cor}
\begin{proof}
Choose the sign of \(B\) to make its area and Chern number positive,
preserving the ratio defining \(A_*\). Apply Corollary~\ref{cor:products}
with \(C=[S^2]\), which has area one and Chern number two. Its lift to
the product gives \(N_{M\times S^2}\mid 2\), so \(N_{M\times S^2}\le2<n+1=d\).
\end{proof}

\subsection{K\"ahler manifolds}

\begin{cor}[Two-point blow-ups]\label{cor:kahler-blow-ups}
Let \(\widetilde X\) be the blow-up of a compact connected K\"ahler manifold
of complex dimension \(d\ge3\) at two distinct points. There is a K\"ahler
form on \(\widetilde X\) for which one Hamiltonian diffeomorphism has
exactly one fixed point and another has exactly two.
\end{cor}
\begin{proof}
Let \(\ell_i\) be the class of a line in the exceptional divisor
\(E_i\cong\mathbb{CP}^{d-1}\), for \(i=1,2\). The tangent bundle of \(E_i\)
has Chern number \(d\) on \(\ell_i\), and its normal bundle is
\(\mathcal O(-1)\). Thus \(c_1(T\widetilde X)(\ell_i)=d-1\). In particular,
\(N_{\widetilde X}\) divides \(d-1\), and \(Q=\ell_2-\ell_1\) is a
sphere class of Chern number zero.

Choose a K\"ahler blow-up form \(\omega_0\) giving both lines the same
small area \(s\). Let \(\beta\) be a closed real \((1,1)\)-form in
\(-\mathrm{PD}[E_2]\). Since \(E_2\cdot\ell_1=0\) and \(E_2\cdot\ell_2=-1\),
the form \(\omega_t=\omega_0+t\beta\) gives the lines areas \(s\) and
\(s+t\). For all sufficiently small \(t>0\), it is K\"ahler and
\(\omega_t(Q)=t\) lies below the threshold at \(\omega_0\).
Theorem~\ref{thm:uniform-small-period} gives both maps since \(N_{\widetilde X}<d\).
\end{proof}

\begin{cor}[Fano manifolds]\label{cor:fano}
Let \(X\) be a smooth complex Fano manifold of dimension \(d\ge3\) and
Picard number \(\rho(X)\ge2\). Arbitrarily close to any K\"ahler form
representing \(c_1(X)\), there is a K\"ahler form for which one Hamiltonian
diffeomorphism has exactly one fixed point and another has exactly two.
\end{cor}
\begin{proof}
Since \(X\) is simply connected~\cite[Theorem~5.3.2]{CampanaPeternell},
Hurewicz identifies \(\pi_2(X)\) with \(H_2(X;\Z)\). Kodaira
vanishing gives \(H^1(X,\mathcal O_X)=H^2(X,\mathcal O_X)=0\), so the
exponential sequence identifies \(\operatorname{Pic}(X)\) with \(H^2(X;\Z)\).
By the universal coefficient theorem this group is the integral dual of
\(H_2(X;\Z)\). Thus \(N_X\) is the divisibility of \(c_1(X)\) in the
Picard group, namely the Fano index. By \cite{KobayashiOchiai},
index at least \(d\) forces \(X\) to be projective space or a smooth
quadric.
Both have Picard number one for \(d\ge3\). It follows that \(N_X<d\).

Fix a K\"ahler form \(\omega_0\) in \(c_1(X)\). Since \(b_2(X)=\rho(X)\ge2\),
there is a nontorsion sphere class \(Q\) in \(\ker c_1(X)\). Represent
a divisor class pairing positively with \(Q\) by a real \((1,1)\)-form
\(\beta\). For all sufficiently small \(t>0\), \(\omega_0+t\beta\) is
K\"ahler and gives \(Q\) area \(t\beta(Q)\). The uniform threshold at
\(\omega_0\) now gives both maps by Theorem~\ref{thm:uniform-small-period}.
\end{proof}

\begin{cor}[Calabi--Yau manifolds]\label{cor:calabi-yau}
Let \(X\) be a compact simply connected Calabi--Yau manifold of complex
dimension \(d\ge3\). For every K\"ahler form \(\omega\) whose cohomology
class lies outside the real lines spanned by classes in \(H^2(X;\mathbb Q)\),
\[
  \min_{\phi\in\Ham(X,\omega)}\#\Fix(\phi)=2.
\]
Such K\"ahler forms exist whenever \(h^{1,1}(X)\ge2\).
\end{cor}
\begin{proof}
By Hurewicz every integral two-dimensional homology class is spherical.
If the spherical periods of \(\omega\) were discrete, they would lie in
\(a\Z\) for some \(a>0\). Then \([\omega]/a\) would have integral
periods, placing \([\omega]\) on a rational line. The hypothesis
therefore gives a dense group of spherical
periods. Since \(c_1(X)\) vanishes on spheres, \(N_X=\infty\) and
Theorem~\ref{thm:uniform-small-period} applies at \(\omega\) itself.
Finally, the K\"ahler cone is open in \(H^{1,1}(X;\R)\). If this
space has dimension at least two, the countably many rational lines
cannot cover the cone.
\end{proof}

\paragraph{A hypersurface in every even dimension \(2d\ge6\).}
Let \(Y\subset\mathbb{CP}^2\times\mathbb{CP}^{d-1}\) be a smooth
hypersurface of bidegree \((3,d)\). It is anticanonical, so adjunction
gives \(K_Y\cong\mathcal O_Y\). Since \(Y\) is ample and \(d\ge3\),
the Lefschetz hyperplane theorem gives \(\pi_1(Y)=0\) and identifies
\(\pi_2(Y)\) with the \(\Z^2\) generated by the two ambient line classes.
Restrict to \(Y\) the product K\"ahler form with line areas \(1\) and
\(\sqrt2\). Its spherical period group is \(\Z+\sqrt2\,\Z\), so
Corollary~\ref{cor:calabi-yau} gives minimum two for this form. For
\(d=3\) this is the bicubic threefold in \(\mathbb{CP}^2\times\mathbb{CP}^2\).

\bigskip
\noindent\begin{minipage}{\linewidth}
\small\raggedright
\textsc{Hao Jiao}\\
Qiuzhen College, Tsinghua University\\
\href{mailto:jiaoh21@mails.tsinghua.edu.cn}{\nolinkurl{jiaoh21@mails.tsinghua.edu.cn}}

\medskip
\textsc{Hang Yuan}\\
Beijing Institute of Mathematical Sciences and Applications (BIMSA)\\
\href{mailto:yuanhang@bimsa.cn}{\nolinkurl{yuanhang@bimsa.cn}}
\end{minipage}
\end{document}